\RequirePackage{fix-cm}
\documentclass[11pt]{article}

\usepackage[T1]{fontenc}
\usepackage[utf8]{inputenc}
\usepackage{lmodern,microtype}
\usepackage[a4paper,margin=27mm]{geometry}
\usepackage{amsmath,amssymb,amsthm,mathtools,mathrsfs,needspace,array,booktabs}
\usepackage{aliascnt,xcolor}
\usepackage{hyperref}
\usepackage[nameinlink,capitalise,noabbrev]{cleveref}
\usepackage{fancyhdr}
\definecolor{inklink}{RGB}{31,72,100}
\hypersetup{colorlinks=true,linkcolor=inklink,citecolor=inklink,
  urlcolor=inklink,pdftitle={Point descendants and symplectic deformations},
  pdfauthor={Jingcao Wu},
  pdfsubject={Rational connectedness under symplectic deformation},
  pdfkeywords={Fano varieties, rational connectedness, symplectic deformation, Gromov-Witten invariants}}
\newtheorem{theorem}{Theorem}[section]
\newaliascnt{proposition}{theorem}
\newtheorem{proposition}[proposition]{Proposition}
\aliascntresetthe{proposition}
\newaliascnt{lemma}{theorem}
\newtheorem{lemma}[lemma]{Lemma}
\aliascntresetthe{lemma}
\newaliascnt{corollary}{theorem}
\newtheorem{corollary}[corollary]{Corollary}
\aliascntresetthe{corollary}
\newenvironment{resultparts}
  {\begin{enumerate}

   \setlength{\itemsep}{.2em}\setlength{\parsep}{0pt}}
  {\end{enumerate}}
\crefformat{enumi}{#2(#1)#3}
\theoremstyle{definition}
\newaliascnt{conjecture}{theorem}
\newtheorem{conjecture}[conjecture]{Conjecture}
\aliascntresetthe{conjecture}
\crefname{conjecture}{Conjecture}{Conjectures}
\Crefname{conjecture}{Conjecture}{Conjectures}
\theoremstyle{remark}
\newaliascnt{remark}{theorem}

\aliascntresetthe{remark}
\newaliascnt{example}{theorem}
\newtheorem{example}[example]{Example}
\aliascntresetthe{example}
\crefname{example}{Example}{Examples}
\Crefname{example}{Example}{Examples}

\newcommand{\C}{\mathbb C}
\newcommand{\Q}{\mathbb Q}
\newcommand{\PP}{\mathbb P}
\newcommand{\OO}{\mathcal O}
\newcommand{\MM}{\overline{\mathcal M}}
\newcommand{\ka}{\kappa}
\newcommand{\pt}{\mathrm{pt}}
\newcommand{\vir}{\mathrm{vir}}
\newcommand{\GW}[3]{\left\langle #1\right\rangle^{#2}_{0,#3}}
\newcommand{\step}[1]{\par\smallskip\noindent\textit{#1.}\enspace}
\DeclareMathOperator{\ev}{ev}
\DeclareMathOperator{\codim}{codim}
\DeclareMathOperator{\Span}{span}
\newcommand{\arx}[1]{\href{https://arxiv.org/abs/#1}{arXiv:#1}}

\DeclareMathOperator{\pr}{pr}
\newcommand{\pnt}{[\pt_X]}
\DeclareMathOperator{\im}{im}
\DeclareMathOperator{\Ob}{Ob}
\DeclareMathOperator{\len}{length}
\DeclareMathOperator{\ord}{ord}
\DeclareMathOperator{\Sym}{Sym}
\DeclareMathOperator{\gr}{gr}
\DeclareMathOperator{\rk}{rank}
\newcommand{\Tor}{\mathrm{tors}}
\newcommand{\fm}{\mathfrak m}
\newcommand{\wt}{\widetilde}
\newcommand{\cA}{\mathcal A}
\newcommand{\cB}{\mathcal B}
\newcommand{\cD}{\mathcal D}
\newcommand{\cE}{\mathcal E}
\newcommand{\cS}{\mathcal S}
\newcommand{\red}{\mathrm{red}}
\newcommand{\M}[3]{\MM_{0,#1}(#2,#3)}
\numberwithin{equation}{section}
\makeatletter
\renewcommand{\@maketitle}{%
  \begingroup
    \centering
    \vspace*{-3.6em}
    {\LARGE\@title\par}
    \ifx\@author\@empty\else\medskip
      {\large\begin{tabular}[t]{c}\@author\end{tabular}\par}\fi
    \ifx\@date\@empty\else\smallskip{\@date\par}\fi
  \endgroup
  \vspace{.25em}}
\makeatother
\title{Point Descendants and Symplectic Deformations}
\author{Jingcao Wu}
\date{}
\begin{document}
\maketitle
\begingroup
\centering\small
School of Mathematics, Shanghai University of Finance and Economics, Shanghai 200433, China\par
\href{mailto:wujincao@shufe.edu.cn}{\texttt{wujincao@shufe.edu.cn}} (J.~Wu, corresponding author)\par
\endgroup
\enlargethispage{.3\baselineskip}

\begingroup
\setlength{\leftmargini}{1em}
\begin{abstract}
We prove that any smooth complex projective variety symplectically
deformation equivalent to a smooth Fano variety is rationally connected.
The proof uses positivity of one-point descendants for classes
represented by simple free curves. We extend the result to rationally connected varieties
with semiample anticanonical bundle when the anticanonical morphism
has local fiber dimension at most one outside a set of codimension
at least two. We also give a positivity criterion for descendants
with two point insertions.

On certain projective bundles the main and boundary contributions
cancel exactly. For splittings with two attaching positions we
give a sufficient test for positivity on finitely many curves.
Under additional hypotheses we compute the multiplicity of the
cone component that can contribute negatively.
\end{abstract}
\endgroup

{\small
\noindent\textit{2020 Mathematics Subject Classification.}
Primary 14M22, 14N35. Secondary 14C17, 14J45, 53D45.

\noindent\textit{Keywords.} Rational connectedness, symplectic deformation,
Fano varieties, Gromov--Witten invariants, virtual fundamental classes.\par}

\section{Introduction}\label{sec:intro}

Koll\'ar asked whether rational connectedness is invariant under
symplectic deformation. Recall that a projective variety is
\emph{rationally connected} if a rational curve passes through
two general points. Smooth complex projective varieties $X$ and
$Y$ are \emph{symplectically deformation equivalent} if there is a
diffeomorphism $\varphi:X\to Y$ and a path of symplectic forms on
$X$ joining a K\"ahler form on $X$ to the pullback of a K\"ahler
form on $Y$.

\begin{conjecture}[Koll\'ar {\cite[Conjecture~4.2.7]{Kol98}}]
\label{conj:kollar}
Let $X$ and $Y$ be smooth complex projective varieties that are
symplectically deformation equivalent. Then $X$ is rationally
connected if and only if $Y$ is rationally connected.
\end{conjecture}

Koll\'ar \cite[Theorem~4.2.10]{Kol98} and Ruan \cite{Rua}
proved the corresponding statement for uniruledness. This implies
\cref{conj:kollar} when $b_2=1$. For threefolds, Voisin \cite{Voi}
settled the Fano case and the case of rationally connected $X$
with $b_2(X)\le2$. Tian \cite{Tian} proved the full threefold
case. In dimension four, Tian \cite[Theorem~1.2]{Tian4} treated
Fano varieties of pseudoindex at least two and rationally connected
varieties with $b_2=2$.

Starr \cite[Theorems~1.5, 1.10 and 1.18]{Sta} used one-point
invariants to treat rational homogeneous spaces and certain
complete intersections in them. Another approach uses a nonzero
genus-zero Gromov--Witten invariant with two point insertions.
On every projective deformation partner, such an invariant gives
a chain of rational curves through two general points. Tausik
\cite{Tausik} and Wu and Zhou \cite{WZ} proved this nonvanishing
for smooth projective toric varieties and rationally connected
threefolds, respectively. Chen, Du and Jiang \cite{CDJ} studied
Gromov--Witten ideals under blowups and projective bundles.

We consider the Fano case of \cref{conj:kollar} in arbitrary dimension.

\begin{theorem}\label{thm:fano}
Let $X$ be a smooth complex projective Fano variety. Every smooth
complex projective variety symplectically deformation equivalent
to $X$ is rationally connected.
\end{theorem}

The Picard number and pseudoindex are unrestricted. The other
variety need not be Fano. For instance, $\mathbb F_0$ and $\mathbb F_2$
are deformation equivalent, and the negative section of
$\mathbb F_2$ has anticanonical degree zero.

Write $\ka_X=c_1(T_X)$ and $d_\beta=\ka_X\cdot\beta$. For an
integral class $\beta$ with $d_\beta\ge2$, set
\begin{equation}\label{eq:defp}
 \begin{aligned}
 p_\beta(X)&=\GW{\tau_{d_\beta-2}([\pt_X])}{X}{\beta},\\
 W_X&=\Span_{\Q}\{\beta\mid d_\beta\ge2,\ p_\beta(X)\ne0\}
       \subseteq H_2(X,\Q).
 \end{aligned}
\end{equation}
The cotangent line is taken on the stable-map space. Empty spaces
contribute zero. Our $p_\beta$ is Starr's first gravitational
descendant $f_\beta$ \cite[Definition~1.8]{Sta}. Starr proved
ampleness of this line over a general point for $J$-irreducible
free classes and gave a spanning criterion using symplectically
pseudo-free classes \cite[Theorems~1.9 and 1.10]{Sta}. Here we
use the criterion $W_X=H_2(X,\Q)$ of \cref{prop:test}.

A nonconstant map $f\colon\PP^1\to X$ is \emph{simple} if it is
birational onto its image, \emph{free} if $f^*T_X$ is globally
generated, and \emph{very free} if $f^*T_X$ is ample.

For a Fano variety $X$ of pseudoindex $\iota_X\ge2$, the preprint
of OpenAI \cite[Proposition~3.1 and Lemma~3.3]{OAI} claims that
the numerical classes of nonconstant free rational curves are
Zariski dense in $N_1(X)_{\C}$ and that, for each such class
$\gamma$, the sum of $p_\beta(X)$ over the integral classes
$\beta$ of numerical class $\gamma$ is positive.
These claims imply \cref{thm:fano} in this range. Indeed, each
such sum has a nonzero term, so $W_X$ maps onto $N_1(X)_{\Q}$.
Since $X$ is Fano, $H^{2,0}(X)=0$ and divisor classes span
$H^2(X,\Q)$. Thus $H_2(X,\Q)\simeq N_1(X)_{\Q}$, and
\cref{prop:test} applies.

Our proof also covers $\iota_X=1$. A simple free class may
split into effective classes, and its evaluation fiber may
have excess components consisting entirely of reducible maps.
We treat this boundary under the following more general hypotheses.

\begin{theorem}\label{thm:point}
Let $X$ be a smooth complex projective variety. Assume that
\begin{enumerate}
\item[\rm(i)] $\ka_X\cdot C\ge0$ for every rational curve $C\subset X$,
\item[\rm(ii)] for each nonzero class $\eta$ with $d_\eta=0$,
the image of $\ev_1\colon\MM_{0,1}(X,\eta)\to X$ has codimension
at least two.
\end{enumerate}
For every $\beta$ with $d_\beta\ge2$ one has $p_\beta(X)\ge0$.
If $\beta$ is represented by a simple free map, then
$p_\beta(X)>0$. If, in addition, $X$ is rationally connected,
then $W_X=H_2(X,\Q)$ and every smooth projective variety
symplectically deformation equivalent to $X$ is rationally connected.
\end{theorem}

The key is to estimate the boundary over a very general point.
The cotangent line comes from the component carrying the mark.
Even if the attached families have excess dimension, we need
only bound the dimension of the marked component with its
attaching points. The boundary correction then integrates to
zero. On the remaining components the cotangent line is nef,
with positive top degree for families of simple maps.

On a rationally connected variety, simple free classes span
$H_2(X,\Q)$ by \cref{lem:span} and the work of Tian and Zong
\cite{TZ}. The span $W_X$ is invariant under symplectic
deformation. A divisor from a positive-dimensional rational
quotient would annihilate it. This gives \cref{thm:fano}.

If trees of degree zero cover a divisor, condition (ii) fails.
We then minimize the ample degree among free curves and free
curves with one such tree attached.

\begin{theorem}\label{thm:semi}
Let $X$ be a smooth rationally connected projective variety with
$-K_X$ semiample. Let $\phi:X\to Z$ be the contraction defined
by a sufficiently divisible multiple of $-K_X$. Assume
\[
  \codim_X\{z\in X:\dim_z\phi^{-1}(\phi(z))\ge2\}\ge2 .
\]
Then $W_X=H_2(X,\Q)$. In particular every smooth projective
symplectic deformation partner of $X$ is rationally connected.
\end{theorem}

\Cref{prop:fin} explains the fiber bound. If $W_X$ were proper,
trees of degree zero through a very general point of some divisor
would sweep out at least a surface in a single fiber.

In larger fibers a simple free class can have zero descendant.
Consider the projective bundle of lines
\[
 X_m=\PP_{\PP^{m-1}}\big(\OO\oplus\OO(-m)\big)
\]
with negative section $S$, a line $\lambda\subset S$ and ruling
fiber $F$. For odd $m\ge3$, the main and boundary contributions
to $p_{\lambda+mF}$ are $1/m!$ and $-1/m!$. They cancel, but
$p_{\lambda+F}=-(m-1)!$ supplies the missing direction in $W_X$.
An extra incidence condition gives a positive invariant even
in the original class $\lambda+mF$ (\cref{cancel}).

The same dimension estimate applies to certain blowups with
curves of negative anticanonical degree (\cref{sec:gap}) and
to two prescribed points (\cref{thm:twopoint}). For example,
on a smooth Fano $n$-fold of pseudoindex $\iota_X$ with
$2\iota_X\ge n$, every simple very free class $\beta$ satisfies
\[
 \GW{\tau_{d_\beta-n-1}([\pt_X]),[\pt_X]}{X}{\beta}>0 .
\]

What determines the sign of a single boundary contribution?
For $d_\beta=3$, imposing a point and retaining a node gives
a space of virtual dimension zero. A divisor from a rational
quotient can force its total degree to vanish while leaving
the signs of the connected components undetermined.

We study a component supported on a product $V\times T$, where
$V$ is a surface of remainders and $T$ a curve of attached maps.
Under the hypotheses of \cref{sec:positions}, every component
of the remainder space containing $V$ contributes positively
after Stein factorization (\cref{th:dim,prop:stein}). If the
connected degree is nonpositive, the obstruction sheaf has a
negative line quotient on a finite cover of one of finitely
many curves on $V$ (\cref{th:special}).

Under the further hypotheses of \cref{th:hyperplane}, only one
hyperplane in the cone over a given excess component can contribute
negatively. Two lengths detect its presence. A characteristic
polynomial gives its multiplicity (\cref{th:det}). We combine
these tests in \cref{cor:short}. The general case of
\cref{conj:kollar} remains open in this approach.

\section{Point descendants and rational connectedness}\label{sec:positivity}

We work over $\C$ with smooth connected projective varieties
unless stated otherwise. We use rational cohomology and complex
codimensions. Curve classes are integral in invariants and rational
in spans. Only finitely many classes occur in bounded ample degree.
Indeed, after a projective embedding the corresponding spaces of
stable maps are of finite type, and the class is locally constant
in families.

\subsection{The spanning criterion}\label{sec:span}
For $\beta\ne0$ we use the convention
\[
 \GW{\tau_{j_1}(\alpha_1),\ldots,\tau_{j_m}(\alpha_m)}{X}{\beta}
 =\int_{[\MM_{0,m}(X,\beta)]^{\vir}}
       \prod_{i=1}^m \psi_i^{j_i}\ev_i^*\alpha_i .
\]
We omit $\tau_0$. Here $\psi_i$ is the first Chern class of
the cotangent line at the $i$th mark. We work with the
Deligne--Mumford stacks, including the stabilizer factors in
all degrees \cite{BF,Beh,Vis}.

Along a symplectic deformation we can choose compatible almost
complex structures continuously. Thus $\varphi$ identifies the
first Chern classes. Comparison of virtual classes and deformation
invariance \cite{LT,Sie,SieC,MS} give
\begin{equation}\label{eq:invariance}
        p_\beta(X)=p_{\varphi_*\beta}(Y),\qquad
\varphi_*W_X=W_Y .
\end{equation}
One can also recover \eqref{eq:invariance} from primary invariants.
Choose $D\in H^2(X,\Q)$ with $D\cdot\beta\ne0$. By the divisor
equation, inserting two copies of $D$ multiplies $p_\beta$ by
$(D\cdot\beta)^2$, since $D[\pt_X]=0$. Genus-zero recursion now
lowers the descendant order \cite{KMgw,FP}. Whenever another
mark is needed in positive degree, insert a divisor pairing
nontrivially with that class and transport it to the other side.
The correction terms have lower order. Torsion classes support
no nonconstant maps, by positivity of ample degree.

\begin{proposition}\label{prop:test}
If $W_X=H_2(X,\Q)$, then every smooth projective variety $Y$
symplectically deformation equivalent to $X$ is rationally
connected.
\end{proposition}
\begin{proof}
Suppose $Y$ is not rationally connected. Choose an almost
holomorphic maximal rationally connected quotient
$\rho:Y\dashrightarrow B$ with $B$ smooth projective and
$\dim B>0$. Over a dense open $U\subset B$ the fibers are
closed in $Y$ and lie in the domain of $\rho$. Every rational
curve meeting a very general such fiber lies in it
\cite[Chapter~IV]{KRC}. Induction gives the same conclusion
for a rational tree.

Let $D$ be the closure of the pullback over $U$ of a general
very ample divisor on $B$. It misses a very general fiber and
has nonzero class, since it pairs positively with an ample
power. If $p_\gamma(Y)\ne0$, evaluation is surjective.
Otherwise a point outside its closed image gives zero.
A map of class $\gamma$ through a very general point therefore
misses $D$. Hence $D$ annihilates $W_Y$, contradicting
\eqref{eq:invariance}.
\end{proof}

We recall two facts about free curves. First, every nonconstant
map $f:\PP^1\to X$ through a very general point is free.
In bounded degree, stratify the nonfree maps with a moving mark
into finitely many smooth strata. If one dominated $X$, evaluation
would have surjective differential at a general member. Moving
the mark adds only values of sections of $f^*T_X$ induced by
vector fields on $\PP^1$. A negative summand prevents surjectivity.
Taking the countable union over degree bounds proves the claim.
For a free map, the nonzero differential $\OO(2)\to f^*T_X$
gives $d_{f_*[\PP^1]}\ge2$.

Second, evaluation at one mark is smooth on the free locus with
smooth domain, since $H^1(\PP^1,f^*T_X(-p))=0$. With one value
fixed at a very general point and $l$ further marks, the dimension
is $d_\beta-2+l$.

We will often require a moving mark to land in a fixed closed
subset of codimension $c\ge1$. Impose this condition before
fixing the first value. Since evaluation at the moving mark is smooth,
this cuts the dimension by at least $c$. For $l=1$ the fiber dimension theorem
then gives the bound $d_\beta-1-c$. On a fixed map only finitely
many positions qualify, since the first value lies outside the
subset. For further flags we use this finiteness alone.

\begin{lemma}\label{lem:span}
On a smooth projective rationally connected variety $X$, the
classes of simple free rational curves span $H_2(X,\Q)$.
\end{lemma}
\begin{proof}
The cases $\dim X\le1$ are immediate. For $n=\dim X\ge2$,
rational connectedness gives $H^{2,0}(X)=0$. By the Lefschetz
theorem on $(1,1)$-classes and hard Lefschetz, the products of
divisor classes with the $(n-2)$nd power of a fixed ample class
span $H^{2n-2}(X,\Q)$. Thus algebraic curves span $H_2(X,\Q)$.
By Tian and Zong \cite[Theorem~1.3]{TZ} it suffices to consider
rational curves.

To the normalization map of such a curve attach very free
rational curves as teeth of a comb. By \cite[Proposition~2.4]{TZ},
applied with twists of degree $-1$, the comb can be chosen to
smooth to a free map from $\PP^1$. The class of the handle is
the class of the smoothing minus the sum of the classes of the
teeth. Finally, if a free map is a multiple cover, the map from
the normalization of its image is free, since pullback under a
finite map of rational curves multiplies all splitting degrees
by the degree of the cover. This proves the assertion.
\end{proof}

\subsection{The marked cotangent line}\label{sec:point}

For a nonzero effective class $\beta$ and a very general point
$x\in X$, write
\[
 F_\beta(x)=\ev_1^{-1}(x)\subset\MM_{0,1}(X,\beta),\qquad
 k=d_\beta-2 .
\]
The refined virtual class on $F_\beta(x)$ has dimension $k$.
Let $[F_\beta(x)]_{\rm main}$ be the sum of the reduced closures
of the components meeting the smooth-domain locus, each with
coefficient one. On this locus the virtual and ordinary cycles
agree by \cref{sec:span}, so these closures have dimension $k$.
An empty sum is zero. The projection formula gives
\[
        p_\beta(X)=\int_{[F_\beta(x)]^{\vir}}\psi_1^k
                      \qquad(k\ge0).
\]

\begin{lemma}\label{lem:psi}
The cotangent class $\psi=\psi_1$ is nef on $F_\beta(x)$.
If $M\subset F_\beta(x)$ is an integral closed substack of
dimension $s$ whose general member is a simple map with smooth
domain, then $\int_M\psi^s>0$.
\end{lemma}
\begin{proof}
To prove nefness, take a complete integral curve in $F_\beta(x)$.
Suppose first that the map on the marked component is generically
nonconstant. Choose a local function vanishing at $x$ whose pullback
to that component has finite order $b$ at the mark on the general
fiber. The lower coefficients vanish on the reduced base. Modulo
the $(b+1)$st power of the ideal of the marked section, the leading
coefficient gives a nonzero section of the $b$th cotangent power.
It extends across special fibers because the mark stays in the
smooth locus.

If the marked component is generically contracted, label the
dual tree after a generically finite cover. Lift to the product
of the vertex spaces with matching node evaluations and close
the lift. The gluing map is proper and finite onto its image,
so this allows further splittings in special fibers. With $l$
incident edges the marked line pulls back from
$\overline{\mathcal M}_{0,l+1}$. Forgetting down to three special
points expresses its class as a sum of effective boundary terms
missing the generic member \cite{FP}. This proves nefness, also
with additional unconstrained marks.

For strict positivity choose a sufficiently ample embedding
$X\subset\PP^N$ with $N\ge2$. Write $A$ for the hyperplane
class and $a=A\cdot\beta$. On $\MM_{0,1}(\PP^N,a)$ let
$\pi,g$ be the universal curve and map. The divisor
$\mathcal H=\pi_*g^*c_1(\OO(1))^2$ pulls back the Chow hyperplane
class under the map to image cycles \cite{CC}. Indeed both
divisors impose incidence with a general codimension-two linear
space. They agree at a general transverse incidence and neither
contains a boundary divisor. Here a general map in the ambient
space is birational onto its image.

Thus $\mathcal H$ is nef. Its top degree on $M$ is positive
because a simple map from a smooth domain is determined by its
image up to the finite choice of a preimage of $x$ on the
normalization.

Let $\Delta_j$ be the boundary divisor with degree $j$ on the
side away from the mark. On $F_\beta(x)$ one has
\begin{equation}\label{eq:psi}
                a^2\psi=\mathcal H+\sum_{j=1}^{a-1} j^2\Delta_j ,
\end{equation}
where the classes on the right are pulled back from the
projective-space stack. We verify the identity there before
restriction. Work over the open of maps with at most one node.
Its complement has codimension at least two by convexity of
$\PP^N$. Denote by $S$ the section of $\pi$, by $R_j$ the
unmarked component above $\Delta_j$, and put $h=c_1(\OO(1))$.
In the Picard group of the universal curve over this open,
\[
       g^*h=aS+\pi^*(\ev_1^*h+a\psi)-\sum_j j R_j .
\]
The two sides have the same degree on each component of each
fiber and agree on $S$. Their difference is a pullback by
cohomology and base change, since a line bundle of multidegree
zero on a tree of rational curves is trivial. Restricting to
$S$ gives the identity. Now square and push forward, using
$\pi_*S^2=-\psi$, $S R_j=0$, and $\pi_*R_j^2=-\Delta_j$.
The last equality follows from the local smoothing equation
at the node. This gives
$\mathcal H=2a\ev_1^*h+a^2\psi-\sum_j j^2\Delta_j$.
The divisor identity extends on the smooth ambient stack.
Restriction to the prescribed first value gives \eqref{eq:psi}.

No $\Delta_j$ contains the general point of $M$. The difference
$a^2\psi-\mathcal H$ is therefore effective on $M$. Intersecting
with the mixed powers of the two nef divisors yields
\[
                    a^{2s}\int_M\psi^s\ \ge\
                    \int_M\mathcal H^s>0 . \qedhere
\]
\end{proof}

\subsection{Boundary contributions and positivity}\label{sec:boundary}
Fix a class $\beta$. We impose no sign condition outside
$F_\beta(x)$. Degrees are anticanonical and additive on subcurves.
The \emph{root} carries the first mark. Its \emph{flags} are the
preimages of the attaching nodes on its normalization. Removing
the root leaves the \emph{branches}. We call a vertex positive
when its map is nonconstant.

\begin{lemma}\label{lem:boundary}
Let $d_\beta\ge2$. Suppose that every nonconstant component of
every map in $F_\beta(x)$ has nonnegative anticanonical degree.
Assume also that for each branch of degree zero attached to a
positive marked vertex, the evaluation image of the one-marked
space in the branch class has codimension at least two.
Then
\begin{equation}\label{eq:main}
             p_\beta(X)=
             \int_{[F_\beta(x)]_{\rm main}}\psi^{d_\beta-2}.
\end{equation}
\end{lemma}
\begin{proof}
Let $B$ be the closed substack of nodal maps in $F_\beta(x)$.
The restrictions of the two classes to $F_\beta(x)\setminus B$
agree, since every map there is free. Exactness of
\[
 A_k(B)\longrightarrow A_k(F_\beta(x))\longrightarrow
 A_k(F_\beta(x)\setminus B)\longrightarrow 0
\]
with rational coefficients \cite{Kre} writes their difference
as a $k$-cycle on $B$. For each integral term $Z$, label and
lift its generic tree as in \cref{lem:psi}. The marked line pulls
back from the root with its flags. If the projection to this
flagged root has image of dimension less than $k$, the lifted
cycle pushes forward to zero. The projection formula then gives
$\int_Z\psi^k=0$, since the lift has positive generic degree.
We can compute the image dimension on the generic stratum.

If the marked vertex is contracted and has $l$ branches, each
contains a nonconstant component through $x$. These components
are free, so $d_\beta\ge2l$. The image on the marked vertex has
dimension at most $l-2<k$.

For Fano varieties of pseudoindex at least two, the boundary
estimate in \cite[\S3.4]{OAI} uses the fact that every branch
has degree at least two. Here we also allow degrees zero and
one by controlling the positions of the corresponding flags.

Now let the root be positive of degree $d_0$. Its unflagged
family over $x$ has dimension $d_0-2$. Let $l_0,l_1,l_2$ count
the branches of degree zero, one and at least two, respectively.
Every nonconstant component of a branch of degree zero or one
is nonfree. Its attaching value lies in a proper closed subset
avoiding $x$ by \cref{sec:span}. Each such flag therefore has
only finitely many positions on a fixed root.

If $l_0>0$, impose the incidence at one degree-zero flag.
Its image has codimension at least two, so the moving-mark
estimate in \cref{sec:span} lowers the bound by at least one.
Only the $l_2$ flags can add parameters, at most one each.
The resulting bound is
\[
          d_0-2+l_2-\mathbf 1_{\{l_0>0\}} < d_\beta-2,
        \qquad
          d_\beta\ge d_0+l_1+2l_2 .
\]
The strict inequality uses that there is at least one branch.
When $k=0$ a strict negative bound excludes the stratum. In
all cases the boundary difference pairs to zero with $\psi^k$.
\end{proof}

\begin{proof}[Proof of \cref{thm:point,thm:fano}]
Apply \cref{lem:boundary} in each class. The right side of
\eqref{eq:main} is nonnegative by \cref{lem:psi}. A simple free
map deforms to simple maps through a very general point, since
evaluation is smooth there and simplicity is open near a
birational map with smooth domain. Its class therefore gives
a strictly positive integral. For rationally connected $X$,
\cref{lem:span} gives $W_X=H_2(X,\Q)$ and \cref{prop:test} applies.

Finally, smooth complex Fano varieties are rationally connected
by Campana and Koll\'ar--Miyaoka--Mori \cite{Cam,KMM}. Ampleness
of $-K_X$ gives both hypotheses of \cref{thm:point}.
\end{proof}

\section{Rational curves of nonpositive anticanonical degree}\label{sec:nonpositive}

Two cases escape the bound in \cref{lem:boundary}. A branch
of degree zero may attach along a divisor, or a branch may
contain a curve of negative degree. In the first case we
minimize over trees. In the second we use an auxiliary divisor.

\subsection{Divisorial families of degree-zero curves}\label{sec:trees}
Let $X$ have dimension $n$ and assume that $\ka_X$ is
nonnegative on rational curves. In this subsection a tree of
degree zero means a connected nonconstant genus-zero stable
map of anticanonical degree zero. All its components then have
anticanonical degree zero.

Fix an ample integral divisor $H$. Given a nonzero functional
$D\in H^2(X,\Q)$ and a prime divisor $S$, let
$\mathcal L_D(S)$ consist of the classes $t$ with
\[
 t\ne0,\qquad d_t=0,\qquad D\cdot t\ne0,\qquad
 S\subseteq\ev_1(\MM_{0,1}(X,t)).
\]
We call $t$ minimal for $(D,S)$ if it minimizes $H\cdot t$
in this set. Minimality concerns the entire pointed tree.
As in \cref{sec:point}, write $F_t(z)$ for its one-point evaluation fiber at $z$.

\begin{proposition}\label{prop:fin}
Suppose $X$ is rationally connected and $d_C\ge0$ on all
rational curves. If $D\ne0$ annihilates $W_X$, there exist
a prime divisor $S$ and a minimal class $t$ for $(D,S)$
such that, for very general $z\in S$, the fiber $F_t(z)$
is positive-dimensional and its maps sweep a locus of dimension
at least two in $X$.
\end{proposition}
\begin{proof}
Suppose that every such minimal class has finite general
fiber over its divisor. Minimize $H\cdot\beta$ over two types
of classes.
\begin{resultparts}
\item A free class $\beta$ with $D\cdot\beta\ne0$.
\item A sum $\beta=\alpha+t$, where $\alpha$ is free,
$D\cdot\alpha=0$, $\alpha\cdot S>0$, and $t\in\mathcal L_D(S)$.
\end{resultparts}
The first set is nonempty by \cref{lem:span}. In either type
the indicated free map is simple. Otherwise its simple factor
still satisfies the same conditions and gives a smaller choice.
In the second type $t$ is minimal for $(D,S)$. Both types have
$d_\beta\ge2$ and $D\cdot\beta\ne0$.

Put $k=d_\beta-2$ and $T=F_\beta(x)$ for very general $x$.
For each component $Y$ of $T$, close a lift of its generic
tree in the proper gluing space. Write $P_Y$ for the image
on the flagged root. If $\dim P_Y<k$, then $\psi^k$ vanishes
on every $k$-cycle in $Y$. Indeed the lift surjects onto $Y$,
so each integral cycle lifts after a generically finite cover.
The marked line comes from $P_Y$ even on special fibers.

\step{Components that can contribute}
Suppose $\dim P_Y\ge k$ and the general map is nodal.
Repeating the count in \cref{lem:boundary} without the
codimension-two assumption leaves only a positive root
of class $\gamma$ with degree-zero branches. The root
dominates a $k$-dimensional component of the unflagged point
fiber, and each flag has finitely many possible positions.
Each attaching value must therefore vary densely in a divisor
$S'$ swept out by its branch. Incidence with any fixed subset
of codimension at least two would lower the dimension.
This excludes in particular the locus where the fiber dimension
jumps over $S'$. We choose $x$ after fixing the finitely many
possible branch classes.

If $D\cdot\gamma\ne0$, the root is a smaller choice of
type (i). Otherwise a branch of class $t'$ satisfies
$D\cdot t'\ne0$. The root meets its divisor $S'$ but is
not contained in it, so $\gamma\cdot S'>0$. The pair
$\gamma+t'$ is a choice of type (ii). Minimality forces
this to be the only branch and $t'$ to be minimal for
$(D,S')$. The finiteness hypothesis now gives $\dim Y=k$.
The same equality holds on every component meeting the
smooth-domain locus by freeness.

\step{Virtual multiplicities}
At a general point of a $k$-dimensional component, choose a
minimal \'etale local embedding in a smooth space of dimension
$a$. After removing trivial pairs, the degree $-1$ term of
the obstruction theory surjects onto the conormal sheaf.
Thus at most $a-k$ equations suffice. In codimension $a-k$
they form a regular sequence, so the virtual multiplicity
is the positive scheme length \cite{BF}.

Remove the components with $\dim P_Y<k$. On the remaining
open the virtual class has the multiplicities just computed.
By localization, the difference from the sum of the weighted
closures is supported on the removed components and pairs to
zero with $\psi^k$. All remaining terms are nonnegative by
\cref{lem:psi}.

\step{Strict positivity}
For type (i) use simplicity. For type (ii) a general free root
through $x$ meets $S$ in finitely many points and at least once.
These points are general in $S$ by the moving-mark estimate
of \cref{sec:span}, applied to any excluded proper closed subset.

Choose an intersection and attach a tail there. By generic
finiteness and properness, closing a dominating family gives
an integral $k$-cycle mapping onto the unflagged root component.
The glued map determines its cut up to finite choice. On the
gluing space the marked cotangent class comes from the flagged
root. It exceeds the pullback of the unflagged class by an
effective collision divisor missing the general member.
Both classes are nef by \cref{lem:psi}, and the unflagged class
has positive top degree by simplicity. Thus the glued cycle has
positive top degree. It lies on a retained component and has
the same dimension. In both cases $p_\beta>0$, contradicting
$D\cdot\beta\ne0$ since $D$ annihilates $W_X$.

\step{The swept locus}
Take $S,t$ with positive-dimensional general fiber and fix
a very general $z\in S$. The locus swept by $F_t(z)$ is closed
by properness. If it had dimension one, only finitely many
irreducible image curves could occur.

For a given map, form the intersection graph of its distinct
image curves. Choose a shortest path from a curve through $z$
to one of nonzero $D$-degree. Such a curve exists since
$D\cdot t\ne0$. Glue the normalizations along consecutive
intersections and mark a preimage of $z$. The mark and the
first node are distinct, as are successive nodes. A coincidence
would shorten the path.

The class $t'$ of this path has $D\cdot t'\ne0$ and
$Ht'\le Ht$. For our very general $z$ every pointed
evaluation image through $z$ in this degree bound contains
$S$, since there are finitely many closed images. Thus $t'$
is a competitor and equality holds. The original map has
exactly these positive components, each taken once.
Nonconsecutive curves cannot meet by the same shortest-path
argument. A contracted subtree would need at least three
external flags counting the mark, forcing either a shortcut
or a later curve through $z$. Hence there are no contracted
components. Only finitely many preimages of the mark and
of the intersections are possible. The resulting finiteness
contradicts the choice of $S,t$.
\end{proof}

Let $U_0$ be the span of the nonzero classes of degree-zero trees
whose one-point evaluation image has dimension $n-1$.
If $X$ is rationally connected, then
\[
                      W_X+U_0=H_2(X,\Q).
\]
Indeed, a nonzero annihilator of $W_X$ detects a class $t$
as in \cref{prop:fin}. Its evaluation image contains $S$ and
is proper, since a tree of degree zero cannot meet a very
general point of $X$. Thus $t\in U_0$.

\begin{proof}[Proof of \cref{thm:semi}]
Suppose $W_X$ is proper and take $S,t$ from \cref{prop:fin}
for a nonzero annihilator. For very general $z\in S$, the
entire fiber over $\phi(z)$ has dimension at most one.
Indeed the local bound gives $\dim\phi(S)\ge n-2$.
If $\phi(S)\ne Z$, its inverse image has dimension at most
$n-1$, so the fiber dimension theorem gives the claim.
If $\phi(S)=Z$, use the general fiber bound on $X$.

Every component of a map in $F_t(z)$ has degree zero and
is contracted by $\phi$. The swept locus therefore lies in
this fiber, contradicting \cref{prop:fin}. Now apply
\cref{prop:test}.
\end{proof}

On $\mathbb F_2$, let $S$ be the negative section and $F$ a
ruling. The unique map through a general point in class $S+F$
has $S$ attached to the ruling. The smoothing line maps
isomorphically to $H^1(S,\OO_S(-2))$ by \cref{jets}, so
$p_{S+F}=p_F=1$.

\subsection{A degree gap and applications to blowups}\label{sec:gap}
We now allow rational curves of negative anticanonical degree.
For the rest of this section let $X$ be a smooth projective
rationally connected variety of positive dimension. For an integral nef
divisor $H$ put
\[
 \mu_H=\min_{\gamma\ {\rm free}} H\cdot\gamma,\qquad
 \nu_H=\min_{\lambda\ {\rm rational},\ \ka_X\lambda\le0}
                                      H\cdot\lambda .
\]
Take nonconstant maps from a smooth rational curve in both
minima, and set the second minimum to infinity for an empty
set. The divisor $H$ can be chosen separately for each class.

\begin{theorem}\label{thm:gap}
If a simple free class $\beta$ satisfies
\[
                         H\cdot\beta<\mu_H+\nu_H ,
\]
then $p_\beta(X)>0$. In particular the conjecture holds
for $X$ if the simple free classes satisfying this inequality, with possibly
different $H$, span $H_2(X,\Q)$.
\end{theorem}
\begin{proof}
A stable map through a very general point contains a free
component through that point, even if the root is contracted.
Its $H$-degree is at least $\mu_H$. Any component of nonpositive
Chern number would cost at least $\nu_H$ more, since $H$ is nef.
Thus every nonconstant component has positive Chern number.
Apply \cref{lem:boundary,lem:psi}, then \cref{prop:test}.
\end{proof}

\begin{corollary}\label{cor:minimal}
Let $B$ be a smooth projective rationally connected variety with a very ample divisor
$A$. Suppose the classes of free lines for $A$ span
$H_2(B,\Q)$. Let $\pi\colon X\to B$ be the blowup along pairwise disjoint
smooth connected centers of codimension at least two.
Suppose that for each center there is a line through a
very general point meeting it and avoiding all the other
centers. Then every smooth projective symplectic deformation
partner of $X$ is rationally connected.
\end{corollary}
\begin{proof}
The blowup is rationally connected by birational invariance
\cite{KRC}. Set $H=\pi^*A$. Contracted curves miss a very general
point and have positive Chern number by the canonical bundle
formula. Hence $\mu_H,\nu_H\ge1$.

In each free line class a general member avoids the centers
by smooth evaluation at a moving mark. Its strict transform is
free. For each center also take a line as in the hypothesis.
Its strict transform passes through a very general point of
$X$, hence is free. All these transforms have $H$-degree one.

From each class meeting a center subtract a combination of
classes avoiding the centers so that the difference pushes
forward to zero. Pairing these differences with the exceptional
divisors gives a diagonal matrix with positive diagonal.
The blowup formula for cohomology now gives the required span.
Apply \cref{thm:gap}.
\end{proof}

\begin{example}\label{ex:hypersurface}
Let $B\subset\PP^{n+1}$ be a smooth hypersurface of degree
$2\le d\le n-1$, and let $C\subset B$ be a smooth complete
intersection of two ample hypersurface sections. The blowup
along $C$ satisfies \cref{cor:minimal} regardless of their
degrees. Indeed $B$ is Fano, $H_2(B,\Q)$ has rank one by weak
Lefschetz, and $C$ is connected by the connectedness theorem for ample intersections.
The directions of lines through a point of $B$ satisfy $d$
equations of degrees $1,\ldots,d$ in $\PP^n$, obtained by
restricting the defining polynomial to a line. Their common
zero locus has dimension at least $n-d\ge1$. The lines thus
sweep out at least a surface, which meets $C$ by ampleness.
Through a very general point these lines are free.

For $M\gg0$ choose the first section of degree $M$ through
a fixed line in $B$. A general such section is smooth by Bertini
off the line and by global generation of the twisted conormal
bundle of rank $n-1>1$ on it. Serre vanishing for the square of
the ideal lifts its general normal derivative. A second general
degree-$M$ section gives a smooth center meeting the line in
$M$ simple points. The strict transform of the line has
anticanonical degree $n+2-d-M$.
\end{example}

\subsection{The annihilator of the span}
Fix an integral ample divisor $H$ and
choose $L$ such that simple free classes of $H$-degree
at most $L$ span $H_2(X,\Q)$, using \cref{lem:span}.
Let $N_{\le0}(s)$ and $N_{>0}(s)$ be the spans of the
simple nonfree rational curve classes of $H$-degree at
most $s$, with respectively nonpositive and positive
Chern numbers. Use zero for an empty span.

\begin{proposition}\label{prop:negative}
For $\nu_H$ finite one has
\[
 H_2(X,\Q)=W_X+
     N_{\le0}(L-\mu_H)+N_{>0}(L-\mu_H-\nu_H).
\]
When $L=\mu_H+\nu_H$, the
last two summands together may be replaced by the
span of simple classes $\lambda$ with $H\lambda=\nu_H$,
$\ka_X\lambda\le0$ and
\[
        \codim \ev_1(\MM_{0,1}(X,\lambda))
                                      \le 1-\ka_X\lambda .
\]

More precisely, suppose $0\ne D\in H^2(X,\Q)$ annihilates
$W_X$. Choose a simple free class $\beta$ of least $H$-degree
with $D\cdot\beta\ne0$ and put $d=\ka_X\beta$.
There is a boundary tree in class $\beta$ through a very general point
with one of the following properties.
\begin{enumerate}
\item Its marked vertex is contracted with $l\ge d$
branches. Some component has negative Chern number.
\item Its marked vertex is free of positive degree and
has zero $D$-degree. For the incident branches write
$\lambda_i$ for their classes, $e_i=\ka_X\lambda_i$,
and $c_i$ for the codimension of the evaluation image
of the one-marked stable maps of class $\lambda_i$.
Some $D\cdot\lambda_i$ is nonzero, and
\begin{equation}\label{eq:defect}
       \sum_i e_i+\max_i\max(0,c_i-1)
                   \ \le\ \#\{i:c_i=0\}.
\end{equation}
\end{enumerate}
\end{proposition}
\begin{proof}
Choose $\beta$ by \cref{lem:span}. By \cref{lem:psi} the main
cycle has positive top cotangent degree. Since $p_\beta=0$,
localization gives a boundary cycle whose image on the flagged
root has dimension at least $d-2$. A contracted root therefore
has $l\ge d$. If all degrees were nonnegative, the free
components through the marked value would give $d\ge2l$,
a contradiction.

For a positive root, its simple factor is free of smaller
ample degree, so $D$ vanishes on the root. A flag with $c_i>0$
has finitely many positions on a fixed root. Imposing just the
condition of highest codimension lowers the root dimension
by at least $\max_i\max(0,c_i-1)$ by \cref{sec:span}. Each
flag with $c_i=0$ adds at most one parameter. Comparing
the resulting bound with $d-2$, starting from the unflagged
dimension $d-\sum_i e_i-2$, gives \eqref{eq:defect}.

If a nonzero $D$ annihilates the proposed right side, the minimal
class $\beta$ above has $H$-degree at most $L$.
The resulting tree has a free component through the
marked value of degree at least $\mu_H$. It also has a
nonconstant component of nonpositive Chern number, by the
strict boundary bound when all are positive. That component
costs at least $\nu_H$. Every free component has zero
$D$-degree by minimality, and every nonfree component, after
factoring out its covering degree, belongs to the indicated
sum. This contradicts $D\cdot\beta\ne0$.

For the sharper assertion suppose $L=\mu_H+\nu_H$ and
take $D\ne0$ annihilating $W_X$ and the smaller span.
The same argument supplies a free component and one of
nonpositive Chern number. These exhaust the degree. Both
are simple by minimality of their respective degrees, and
the nonfree curve cannot contain the very general marked
value. Stability leaves just a free marked root with one
nonfree branch. Its evaluation image is proper, since a
decomposition in the same class would require a nonpositive
component of degree at least $\nu_H$ or have positive total
anticanonical degree. An irreducible map in that class cannot be free.
Equation~\eqref{eq:defect} now gives the displayed
codimension bound. Thus $D$ annihilates both components,
contrary to $D\cdot\beta\ne0$.
\end{proof}

\section{Two-point Gromov--Witten invariants}\label{sec:reach}

Let $V$ be a smooth rationally connected projective variety of
dimension $n>0$ satisfying (i) and (ii) of \cref{thm:point}.
Degrees here are anticanonical unless otherwise specified.
Write $\ell$ for the least degree of a nonconstant free map
from $\PP^1$. For a fixed bound on ample degree, let $S_e$
be the closure of the locus swept out by nonconstant nonfree
maps from $\PP^1$ of degree $e$ within that bound. Consider
the condition
\begin{equation}\label{eq:swept}
           \dim S_e\le\ell+e-1
                  \qquad (0\le e<n-\ell)
\end{equation}
for every ample degree bound. When $e\ge n-\ell$ the same
inequality is automatic since $S_e$ is proper.

\begin{theorem}\label{thm:twopoint}
Assume \eqref{eq:swept}. For each class $\beta$ with
$t=d_\beta\ge n+1$ one has
\begin{equation}\label{eq:twoGW}
          \GW{\tau_{t-n-1}([\pt_V]),[\pt_V]}{V}{\beta}\ge0 .
\end{equation}
The inequality is strict for every class of a simple very
free map. In particular a strictly positive invariant of this
form exists. For Fano $V$ it suffices that $\ell+\delta\ge n$,
where $\delta$ is the smallest anticanonical degree of a
nonconstant nonfree map, taken as infinity if no such map
exists. This holds if $2\iota_V\ge n$.
\end{theorem}
\begin{proof}
\step{An incidence estimate}
We first use only (i) and (ii) of \cref{thm:point}. Take $L$
to be a very general complete intersection of $j$ very ample
divisors, $1\le j\le n$, or a very general point with $j=n$.
For $\lambda\ne0$ put
\[
 R_\lambda(L)=\ev_1\big(\ev_2^{-1}(L)\big)
 \quad\text{on }\MM_{0,2}(V,\lambda).
\]
This is a closed subset of $V$. We assign the empty set
infinite codimension.

We claim that if
\begin{equation}\label{eq:cost}
             \codim_V R_\lambda(L)\ge j+1-d_\lambda
        \quad\text{for every } \lambda\ne0
                     \text{ with }0\le d_\lambda\le j,
\end{equation}
then for $t=d_\beta\ge j+1$ one has
\[
               \GW{\tau_{t-j-1}([\pt_V]),[L]}{V}{\beta}\ge0 .
\]
The inequality is strict if $\beta$ is represented by a simple
very free map.

Fix $L$ and choose $x\in V\setminus L$ very general.
On the locus with values in $\{x\}\times L$, the first
cotangent class pulls back from $F_\beta(x)$ under the map
forgetting the second mark. Indeed, a collision would force
the two values to coincide.
The expected dimension is $k=t-j-1$. The smooth-domain locus
is regular of this dimension when nonempty. For two points use
generic smoothness of joint evaluation on the free locus.
For a complete intersection apply Bertini successively to
the base point free pullbacks at the second mark, then take
a very general first fiber. The virtual and ordinary cycles
therefore agree on this open.

As in \cref{lem:boundary}, it suffices to show that the image
of each boundary stratum on the flagged root has dimension
less than $k$.

If the first vertex is contracted, the second mark lies on one of the $l\ge2$ branches.
This branch is nonconstant by stability and reaches $L$
from $x$, so its degree is at least $j+1$ by \eqref{eq:cost}.
The other branches have degree at least two, since each
contains a nonconstant component through $x$. Thus
$k\ge2(l-1)>l-2$, the last number being the dimension of
the marked vertex space.

Suppose both marks lie on the same nonconstant component
of degree $t_0$. Before adding the flags the
dimension is at most $t_0-j-1$. Each branch of degree at
least two adds at most one parameter. Branches of degree
zero or one have only finitely many possible positions on a
fixed root. If every branch has degree zero, use one of them
to lower the dimension bound by at least one. Indeed impose
the codimension-two condition at its moving flag before
either of the two incidences. Imposing $L$ at the second
mark and $x$ at the first then costs $j+n$ dimensions, or
gives an empty locus, by generality. In all cases the bound
is strictly less than $k$.

Finally, suppose the root is nonconstant and the second mark
lies on a branch. Write $t_0$ for the degree of the first vertex and $e$ for
the degree of the branch to $L$. This branch has nonzero
curve class $\lambda$ by stability. Its flag on the root has
value in $R_\lambda(L)$. Before fixing $x$, evaluation at
the flag on the free root is smooth. Imposing that incidence
and taking the very general first fiber bounds the dimension
of the root with this flag by
\[
       t_0-1-\max(0,j+1-e)\ \le\ t_0+e-j-2 .
\]
Each other branch contributes at most its anticanonical degree
to the dimension, since a branch of degree zero has finitely
many positions. The resulting upper bound is $k-1$.

Localization and the projection formula now reduce the integral
to the ordinary main cycle. Its cotangent degree is nonnegative
by \cref{lem:psi}. For a simple very free map the joint evaluation
is smooth at any pair of distinct parameters, so its family has
dominant joint evaluation. Over $x$ it meets general $L$ in the
expected dimension. On a component meeting this simple locus,
forgetting the second mark is generically finite onto its image,
since the curve contains $x\notin L$. Apply the strict part of
\cref{lem:psi} to that image.

\step{Specialization to two points}
Take $L=\{y\}$ with $y$ very general. No tree of degree zero
meets $y$. For $t'=d_\lambda>0$ we claim that
$\dim R_\lambda(y)\le t'-1$. Follow the path between the two
marks from $y$, ignoring contracted components but keeping
their attaching values. The path has degree at most $t'$.
A constant path reaches only $y$. Otherwise its first
nonconstant component is free of degree at least $\ell$.

A free component of degree $d$ starting in a locus of dimension
$q$ reaches a locus of dimension at most $q+d-1$, by smoothness
of the first evaluation on two-marked free maps. This proves
the claim for paths of free curves. Otherwise let $e$ be the
degree of the last nonfree component. The path up to this point
has degree at least $\ell+e$, and its endpoint lies in $S_e$.
By \eqref{eq:swept}, the dimension reached is at most this
partial degree minus one. Apply the free estimate to the remaining
components. Only finitely many types occur in bounded ample
degree. Thus \eqref{eq:cost} holds for $j=n$, giving
\eqref{eq:twoGW} and the strict inequality for simple very
free classes.

\step{Existence and the Fano case}
For existence, use a very free map on $V$ \cite[Chapter~IV]{KRC}.
When $n=1$, use an isomorphism from $\PP^1$. When $n\ge2$,
a general deformation of a very free map is simple. Indeed
a degree-$q$ cover of a simple very free map of degree $e$
varies in unmarked dimension at most
\[
             n+e-3+2q-2<n+qe-3
                     \qquad(q\ge2,\ e\ge n+1\ge3).
\]
Here $2q-2$ is the dimension of covers of a fixed normalization
modulo reparametrization of the source. The simple factor of a
very free cover is very free. Since only finitely many classes
and covering degrees occur, the multiple covers cannot exhaust
a very free component. The same argument after precomposition
by covers gives simple very free maps of degree divisible by
any prescribed integer when $n\ge2$.

Finally the stated bounds on $\ell$ and $\delta$ for a Fano
variety force all the $S_e$ in \eqref{eq:swept} to be empty.
Here $\iota_V$ denotes the minimum anticanonical degree of a rational
curve on $V$, so $\ell,\delta\ge\iota_V$.
\end{proof}

\section{Cancellation of point descendants}\label{sec:example}

A single attachment can cancel the entire contribution
from simple maps. We compute its sign by following the
obstruction to smoothing the node. A \emph{tail} is a connected
subcurve separated from the marked root by one node.

\subsection{The smoothing map}
Consider a smooth open family of maps consisting of a free root
through $x$ and a tail in a smooth divisor $S$. The root meets $S$
transversely at the attaching point. Assume the tail map $g$ is
free in $S$, with $g^*N_{S/X}\simeq\OO(-m)$, $m\ge2$. Use $q$
for the marked point on the tail at the node. Let $\pi_t,f_t$ denote
its universal curve and map, and put $L=f_t^*N_{S/X}$. Write
$y=\psi_q$ and $\xi=\ev_q^*c_1(N_{S/X})$.

\begin{lemma}\label{jets}
Assume the family consists of all local deformations of the two
smooth pointed pieces meeting the stated open conditions, with
the tail moving in $S$. On this family the obstruction bundle before smoothing is
$E=R^1\pi_{t*}L$. Allowing smoothing replaces it by
$E'=R^1\pi_{t*}L(q)$. The two Euler classes are
\begin{equation}\label{jetsEq}
 c_{m-1}(E)=(\xi-y)\,c_{m-2}(E'),\qquad
 c_{m-2}(E')=\prod_{i=2}^{m-1}(\xi-i y).
\end{equation}
\end{lemma}
\begin{proof}
The tail supplies all tangent directions to $S$ at $q$ by freeness.
Moving the root flag supplies the remaining normal direction by
transversality. The matching map in the normalization sequence is
therefore surjective even with the first point fixed. Freeness of
the root gives $H^1(f_0^*TX(-p))=0$ and freeness inside $S$ gives
$H^1(g^*TS)=0$. The remaining obstruction before smoothing is
$H^1(g^*N_{S/X})$.

In the local equation $uv=\epsilon$ the derivative of the root
normal to $S$ gives a principal part with a simple pole on the tail.
It identifies the node smoothing line with $L(q)|_q$.
The connecting homomorphism of $0\to L\to L(q)\to L(q)|_q\to0$
is injective because $H^0(L(q))=0$ on every fiber. Its cokernel is
$E'$. The reduced family obtained by gluing is smooth on this open,
and its tangent dimension equals that of the full evaluation fiber
there. Indeed the only possible extra direction, smoothing, was just
excluded, and $H^0(g^*N_{S/X})=0$. Thus the full fiber is smooth
there, with virtual class given by the Euler class of $E'$
\cite[Prop.~5.6]{BF}. Finally $L(iq)|_q$ has first Chern class
$\xi-iy$ and $L((m-1)q)$ has degree $-1$. The successive exact
sequences give \eqref{jetsEq}.
\end{proof}

At a fixed attaching value, $\xi=0$. If the tail family at that
value is proper of dimension $m-2$ and the hypotheses hold on all of
it, its contribution after smoothing is
\begin{equation}\label{signed}
             (-1)^{m-2}(m-1)!\int y^{m-2}.
\end{equation}

Smoothing removes the first factor. We need this calculation
only over a general root, where the tail family is proper.

\subsection{Cancellation on a projective bundle}
Let $m\ge3$ be odd. Use the convention of lines for the bundle
\[
 X=\PP_{\PP^{m-1}}\bigl(\OO\oplus\OO(-m)\bigr),\qquad
 D=\pr^*c_1(\OO_{\PP^{m-1}}(1)),\qquad B=S+mD ,
\]
where $S$ is the section with normal bundle $\OO(-m)$. Write $F$
for the fiber curve and $\lambda$ for a line of $S$. The two nef divisors $D,B$ are dual to $\lambda,F$. In fact $B$
is the tautological class of the dual of the universal line and
is globally generated. The effective semigroup is generated by
$\lambda,F$. In particular, for $\beta_j=\lambda+jF$,
\[
 S\cdot\beta_j=j-m,\qquad d_{\beta_j}=2j.
\]
A free class $b\lambda+jF$ with $b>0$ deforms out of $S$,
so $j\ge mb$. A line in the disjoint section with normal
bundle $\OO(m)$ is simple and free by the tangent sequence.
Its class $\beta_m$ thus has least degree for every ample
polarization among simple free classes of nonzero $D$-degree.
Here $-K_X=2B$ is nef and $B$ contracts $S$ to a point.

\begin{theorem}\label{cancel}
The two contributions to $p_{\beta_m}$ are
\[
       \int_{\rm main}\psi^{2m-2}=\frac{1}{m!},
 \qquad
       \int_{\rm boundary\ correction}\psi^{2m-2}=-\frac{1}{m!}.
\]
Nevertheless $p_{\beta_1}=-(m-1)!$ and, in the original class $\beta_m$,
\begin{equation}\label{mixedpos}
 \GW{\tau_{2m-3}(\pnt),A^2}{X}{\beta_m}
 =\frac{(m-1)(A\cdot F)^2+(A\cdot(\lambda+F))^2}{(m-1)!}
\end{equation}
is positive for every ample $A$.
\end{theorem}

\begin{proof}
\step{The boundary contribution}
Consider a reducible map of class $\beta_j$ through $x$,
where $1\le j\le m$. A contracted root with $l\ge2$ branches
contributes at most $l-2<2j-2$ parameters on the root, since
each branch has degree at least two. A positive root must be
vertical, of class $hF$ with $1\le h\le j$, by minimality
of $\beta_m$ among free horizontal classes.

Before adding flags the root varies in dimension $2h-2$.
A degree-zero branch must have class $\lambda$, with finitely
many attaching positions over $S$. Each other branch uses at
least two degrees and adds at most one parameter. For $h<j$
the bound is $2h-2+(j-h)<2j-2$. The projection argument of
\cref{lem:boundary} discards these strata and any proper
closed subfamily of the remaining roots with finite flags.

Only a general degree-$j$ map of a fiber with one attached line in
$S$ remains. There are $j$ transverse choices of flag. The tail
lines through the fixed value in $S$ form $\PP^{m-2}$ with cotangent
line $\OO(1)$, by taking the direction of the line. \cref{jets}
gives a smooth open component disjoint there from the main locus.
The projected virtual multiplicity per choice is
$(-1)^{m-2}(m-1)!$ by \eqref{signed}. This fiber calculation
determines the pushforward in top dimension on the root family.
The marked cotangent class is the unflagged class on the proper
matching stack, since the two values $x$ and $S$ cannot coincide.
One may equivalently subtract closures of representatives on this
open and the smooth-domain open, and use Chow localization on the
complement. The dimension bounds just proved discard that complement.
For the vertical class $jF$ the entire map lies
in the ruling through $x$. Deformations normal to the fiber
are constant base directions removed by the point condition,
so $p_{jF}(X)=p_j(\PP^1)$. Since $p_j(\PP^1)=1/(j!)^2$
by the projective-space mirror formula
\cite{CCIT}, the boundary correction is
\begin{equation}\label{bnum}
               (-1)^{m-2}\frac{j(m-1)!}{(j!)^2}.
\end{equation}
For $j<m$ the smooth-domain locus through $x$ is empty, so
\eqref{bnum} is the entire invariant. At $j=m$ the main cycle means
the closures of the smooth-domain components with multiplicity one.
All maps on that open are free by generality of the prescribed point.

\step{The total invariant}
The toric divisors are $m$ copies of $D$, together with
$S$ and $B$. Use variables $u,v$ for $\lambda,F$ in the toric
$I$-function with leading term $z$, at zero divisor input.
By the toric mirror theorem \cite[Thm.~31 and Cor.~32]{CCIT}
the term of order $u$ in the constant power of $z$ is
$(-1)^{m-1}(m-1)!\,uS$. This follows from the numerator
$\prod_{i=0}^{m-1}(S-iz)$ and denominator $(D+z)^m$,
including the leading factor $z$. No other term linear in $u$
contributes a nonnegative power of $z$.
In class $\beta_m$ the toric degrees are
$1,\ldots,1,0,m$. Thus the scalar coefficient of
$uv^mz^{1-2m}$ is $1/m!$. On the $J$-function side the
only coordinate change affecting the scalar term at order $u$
is the displayed divisor shift acting on the vertical series.
Its exponential prefactor of positive cohomological degree
has zero scalar projection. Since $S\cdot mF=m$, the
divisor equation gives
\[
 \frac{1}{m!}=p_{\beta_m}
     +(-1)^{m-1}(m-1)!\,m\,p_{mF},\qquad
 p_{mF}=\frac{1}{(m!)^2}.
\]
Thus $p_{\beta_m}=0$ for odd $m$. Subtracting \eqref{bnum}
gives the stated main integral.

\step{The extra incidence}
For every nonzero effective class $\eta$, put
$U_\eta=(\ev_1)_*[\MM_{0,1}(X,\eta)]^\vir$,
identified with its Poincar\'e dual of complex codimension
$2-d_\eta$. For $d_\beta\ge3$ and a divisor $A$ we have
\begin{align}
 I_1(A)&=\GW{\tau_{d_\beta-3}(\pnt),A^2}{X}{\beta} \notag\\
       &=(A\cdot\beta)^2p_\beta-
         \sum_{\alpha+\eta=\beta}
            (A\cdot\eta)^2
          \GW{\tau_{d_\beta-3}(\pnt),U_\eta}{X}{\alpha},
           \qquad \alpha,\eta\ne0 .
 \label{cut}
\end{align}
Indeed add two primary insertions of $A$ to the one-point
invariant and use the divisor equation. Apply genus-zero recursion
at the point with the divisors on the opposite side. A constant
opposite side gives $A^2$, while on a positive one the divisor
equation twice gives $(A\cdot\eta)^2 U_\eta$.
Stability forces the side carrying the point insertion to have nonzero class.

We now take $\beta=\beta_m$. In \eqref{cut} only $F$,
$\beta_1$ and $\lambda$ can occur as the class $\eta$ on the
unmarked side by codimension. For $\lambda$ the output has
codimension two and restricts to zero on the fixed fiber containing
the other side. For $F$ and $\beta_1$ the output is the unit times
$p_F$ and $p_{\beta_1}$, respectively. The string equation gives
\[
 I_1(A)=-(A\cdot F)^2p_{\beta_{m-1}}
 -(A\cdot\beta_1)^2p_{\beta_1}p_{(m-1)F}.
\]
Substitution proves \eqref{mixedpos}.
\end{proof}

Thus $F$ and $\beta_1$ already span $H_2(X,\Q)$ and belong
to $W_X$. For $m=3$ the lines through the attaching value
form a pencil. The remaining obstruction line has degree
$-2$ on this pencil, giving the sign of each attachment.

\section{The geometry of two attachments}\label{sec:input}

In \cref{sec:example}, smoothing removed one factor from the
Euler class in \eqref{jetsEq}. We now retain a distinguished
node and allow the other nodes to smooth. How does one read
the sign of the resulting virtual degree?

Let $X$ be a smooth complex projective $n$-fold. We allow
rational curves of any anticanonical degree. Write $F_\gamma(u)$
for the one-point fiber even at special values of $u$.
Fix $d_\beta=3$ and a very general $x\in X$. For each splitting
$\beta=(\beta-t)+t$ into nonzero effective classes, put
\[
 \cD(t)=
   \big(\M{2}{X}{\beta-t}\big)_{\ev_1=x}
            \times_{\ev_2,X,\ev_1}\M{1}{X}{t}.
\]
This space has virtual dimension zero. We call the degree of
its virtual class on a connected component a \emph{connected degree}.

Suppose a symplectic deformation partner $X'$ of $X$ has a
positive-dimensional maximal rationally connected quotient.
Let $D_0$ be the class on $X$ transported from the divisor
on $X'$ constructed in the proof of \cref{prop:test}. Then
\begin{equation}\label{eq:cutvanish}
    D_0\cdot\beta\ne0\quad\Longrightarrow\quad
    \deg[\cD(t)]^\vir=0\quad\text{for every splitting }t .
\end{equation}
Indeed the cutting axiom \cite{Beh} expresses this degree as a
contraction of primary invariants with the diagonal pairing,
with a point insertion on the first factor. The contraction
transfers to $X'$ by the invariance used in \cref{sec:span}.
If either transported class is ineffective, the corresponding
tensor vanishes. Otherwise a matching pair through a very
general point would give a rational tree in a single quotient
fiber. Its pairing with the chosen divisor would be zero,
contrary to $D_0\cdot\beta\ne0$.

Only the sum of the connected degrees occurs in
\eqref{eq:cutvanish}. If it vanishes, one positive term forces
a negative term elsewhere. We study a single term without
assuming vanishing. We use roots and flags as in \cref{sec:boundary}.
The map beyond the unique root node below is the \emph{far map}.
Our geometric hypotheses concern reduced supports. Virtual
classes retain the full scheme structures.

\subsection{The two attaching positions}\label{sec:positions}
Write $\cA$ for the space on the marked side of the node
and $\cE$ for the space on the other side. To record both
attaching positions we also need $\cA_2$. Thus
\begin{align*}
 \cA &= \M{2}{X}{\beta-t}_{\ev_1=x},
    & e&=\ev_2,\\
 \cE &= \M{1}{X}{t},
    & \epsilon&=\ev_1,\\
 \cA_2 &= \M{3}{X}{\beta-2t}_{\ev_1=x},
    & \Phi&=(\ev_2,\ev_3).
\end{align*}
Put $X_t=\epsilon(\cE)_{\red}$ and $k=2-d_t$. The three
virtual dimensions are $k$, $n-k$ and $2k-1$, respectively.
Write $\pi:\cA\to\cB=F_{\beta-t}(x)$ for the map forgetting
the second mark $c$.

Fix a very ample divisor $H$. Write $\beta=\alpha+r+2t$ with
$\alpha,r$ nonzero effective classes, and set $s=r+t$ and
$b=r+2t$. Thus $r$ is the class beyond the root before either
attachment, $s$ after one, and $b$ after both.

\smallskip
\noindent\textit{Hypotheses on the attachment.}
\begin{enumerate}
\item[(a)] There are distinct points $y,z\in X$ such that
$\epsilon^{-1}(z)_{\red}$ is an irreducible curve $T$ and
$\dim F_b(y)\le3$.
\item[(b)] An irreducible surface $V$ with $e(V)=\{z\}$ supports
a connected component of $e^{-1}(X_t)$. All its members
have the same free root of class $\alpha$ with smooth domain,
fixed first mark and a single fixed outgoing flag of value $y$.
The mark $c$ lies on the far map of class $s$.
\item[(c)] For a general member of $V$, $c$ lies on a positive
vertex. Moving $c$ along this vertex as the member varies
sweeps out a threefold $W$.
\item[(d)] Some $P_2\in\cA_2$ has this root and two flags $p,q$
over $z$ on its far map of class $r$. Their positions remain
distinct after forgetting both flags and stabilizing. Attaching
a member of $T$ at either flag and keeping the other as $c$
gives a member of $V$.
\end{enumerate}
We call (d) a \emph{switch}. Varying the attached map in $T$
traces two \emph{restoration curves} on $V$, one for each
choice of flag. By connectedness of $T$, it suffices to check
(d) for one attachment at each flag. A position may be a node
after stabilization, in which case the flagged source has a
trivalent contracted component. We allow all such switches
and assume (a)--(d) throughout the rest of the paper.

\begin{lemma}\label{lem:all}
\begin{resultparts}
\item The maps in $T$ are birational onto their images with smooth domain. There are
only finitely many two-marked maps of class $r$ with values
$y,z$.
\item At each switch $P_2$ is isolated in $\Phi^{-1}(X_t^2)$.
On a restoration curve the restored node is the unique cut
of class $t$ excluding both marks.
\item After removing the root and forgetting $c$, the image $V_y$
of $V$ is an irreducible component of $\cS=F_s(y)$ of
dimension two.
\end{resultparts}
\end{lemma}
\begin{proof}
Joining to a fixed two-pointed $r$-map gives
$\dim F_{2t}(z)\le3$, since the distinguished cut is recovered
among finitely many choices. If a pointed $t$-map had two
positive vertices, double every positive vertex independently,
lifting the flags and keeping contracted vertices unchanged.
This gives at least four parameters through $z$. Indeed a
degree-$a$ cover of a fixed rational curve up to source
automorphisms has $2a-2$ parameters, and a general choice
allows all prescribed flags to lift in finitely many ways.
Factorizations of a given finite map have finite ambiguity up to
isomorphism by separability and the finiteness of intermediate
fields. Similarly a single component of covering degree $a>1$
would give $4a-2$ parameters by covers of degree $2a$.
With just one mark, a single positive component forces smooth
domain. Doubling the varying members of $T$ now uses three
parameters. Gluing to any family of two-pointed $r$-maps
through $y,z$ proves the asserted finiteness.

On the once-marked stabilization of such a remainder no
contracted component lies over $z$, since a second mark could
move along it. Thus retaining two distinct positions over $z$
gives finitely many possibilities. If a curve of double
contacts passed through $P_2$, choose both attached maps on a
proper cover of the curve using the two evaluations. Glue at
one position, leaving the other marked. By (b) and (d) the
whole connected family has remaining value $z$. Reversing
the positions forces both values to stay $z$. Cutting off
the fixed root and the attached end therefore gives a fixed
remainder by the preceding finiteness, a contradiction.
Here the cut lies beyond the root since the sole outgoing
class there is $s$ with $Hs>Ht$. Distinctness of the two
stabilized positions persists in a neighborhood.

Two different cuts of class $t$ excluding the marks cannot
nest by equality of degrees and stability. Two disjoint such
cuts at a restoration would give three disjoint $t$-ends
after completing at $c$, one at $z$. Remove them and attach
a triple cover at that position in the remaining tree.
This gives four parameters in $F_b(y)$, impossible.

\step{The component obtained by removing the root}
The mark is generically isolated at its prescribed value
on a positive component, so $\dim V_y=2$. At a restoration
keep the restored node after forgetting $c$. The incidence
of its two pieces has dimension at most one there. Indeed
the terminal map has smooth domain on a neighborhood of
the restoration by the first assertion and openness. Precomposing it with arbitrary double
covers adds two parameters and gluing yields maps in $F_b(y)$.
Recovery is finite by the same factorization argument.
Persistence of this node is given by one smoothing parameter
on a local chart of $\cS$, since normalizing a curve at a
retained node gives exactly the indicated incidence.
Consequently the local dimension of $\cS$ is at most two.
\end{proof}

\begin{proposition}\label{prop:terminaldim}
Every component of $\cE$ meeting $T$ has dimension $n-k$
and evaluates generically finitely onto its image. Moreover
$3\le k\le n-2$. The locus
$Z_t=\{w\in X:\dim F_t(w)\ge1\}$ has local dimension at
most $n-k-2$ at $z$.
\end{proposition}
\begin{proof}
Put $m=\dim_z X_t$. Intersect $\cA_2$ with two copies of
an $m$-dimensional component of $X_t$ through $z$, using the
$2n$ equations of the diagonal in $X^2\times X^2$. Isolation
at $P_2$ in \cref{lem:all} gives $2k-1+2m\le2n$, hence
$m\le n-k$.

Take a component $M_1$ meeting $T$, with evaluation image $E$
of dimension $m'$. Its general member has smooth domain by
\cref{lem:all}. Choose a smooth projective resolution
$\widetilde E\to E$. The generic map meets the isomorphism locus
and lifts uniquely by properness. After a finite base change
and shrinking, this lift spreads out to a family covering a
dense subset of $\widetilde E$. Projection recovers the original
maps, so the family has dimension $\dim M_1$ in the pointed
map space.

A general lift $h:\PP^1\to\widetilde E$ is free by the
dominance argument of \cref{sec:span}. Put
$d_E=-K_{\widetilde E}\cdot h_*[\PP^1]$. The one-pointed
space at $h$ is smooth of dimension $m'+d_E-2$ by
Riemann--Roch \cite{KRC}. Thus
\[
                     \dim M_1-m'\le d_E-2.
\]

A positive-dimensional general fiber of evaluation on $M_1$
would give $d_E\ge3$. Precompose $h$ with a double cover.
The resulting map is free of degree $2d_E$ on $\widetilde E$.
Its pointed deformations dominate $\widetilde E$ and have
dimension $m'+2d_E-2$. On the open of smooth maps meeting
the isomorphism locus, projection to $X$ has finite fibers
by uniqueness of lifts. Close the projected family in
$\M{1}{X}{2t}$. Its evaluation image is $E$ by properness,
so its fiber at $z$ has dimension at least $2d_E-2\ge4$.
This contradicts the bound on $F_{2t}(z)$ in the proof of
\cref{lem:all}.

The expected dimension bound now gives
$n-k\le\dim M_1=\dim E\le m\le n-k$.
The members of $T$ sweep a surface, since their images and
the preimages of $z$ determine the maps up to finite choices.
Hence $n-k\ge2$. On each $M_1$ the union of its positive-dimensional
evaluation fibers is a proper closed subset and its image has
dimension at most $n-k-2$. Properness lets us discard all other
components near $z$, proving the assertion about $Z_t$.
For the remaining inequality, take the Stein factorization
of $e$ on coarse spaces. The point corresponding to $V$
is isolated over $X_t$ by (b) and connectedness of Stein
fibers. Every component of $\cA$ through $V$ therefore has
evaluation image of dimension at most $k$ by the diagonal
bound. At least one such image contains $W$, by moving $c$
as in (c), so $k\ge3$.
\end{proof}

\subsection{Components containing the surface of remainders}\label{sec:dim}

Take the Stein factorization on the coarse space of $\cA$,
writing the composite from the stack as
\[
       \cA\xrightarrow{\rho} S\xrightarrow{\nu} X.
\]
Here $\nu$ is finite. The point $a_0$ corresponding to $V$
is isolated in $\nu^{-1}(X_t)$. Otherwise a complete curve
there through $a_0$ would have connected inverse image under
$\rho$. By (b) it would map to $z$, contradicting finiteness.
For each irreducible component $Y$ of $\cA$ meeting $V$,
we obtain
\begin{equation}\label{eq:dim}
        \dim Y\ge k,\qquad \dim e(Y)=\dim\rho(Y)\le k .
\end{equation}
The first bound is the virtual dimension estimate. For the
second, intersect $\rho(Y)$ with a component of $X_t$ of
dimension $n-k$ through $z$ using the $n$ equations of the
diagonal of $X$. Reduced supports suffice for these bounds.

\begin{lemma}\label{lem:rigid}
On a complete integral curve of stable maps with fixed first
value and generically positive first vertex, suppose the first
cotangent degree is zero. After labeling the generic nodes,
the first vertex with \emph{all} its incident flags and marks
is constant as a stable map on the curve.
\end{lemma}
\begin{proof}
Pass to a finite cover to follow the vertex and its flags
by proper labeled gluing. Forget the other flags on this
vertex and stabilize. The original cotangent at the first
mark is the resulting one plus effective collision terms.
For the resulting generically smooth one-pointed family
of class $d$ with total map $F$ and source surface $P$,
the fixed-value identity is
\begin{equation}\label{eq:energy}
 (Hd)^2\deg\psi=H^2\cdot F_*[P]+\sum_l(Hl)^2\deg\delta_l .
\end{equation}
Here $\delta_l$ counts nodes splitting off class $l$ away
from the mark, with their orders. This is \eqref{eq:psi} for
the polarization $H$. Its proof only requires the marked value
to be constant. Every term on the right is nonnegative, so
the unflagged cotangent degree and all collision degrees vanish.

The common integral image has normalization $\PP^1$. On the
normal smooth-source family over the normalized base the map
factors through that normalization. Choose inverse images of
three distinct values on it after finite base change. The
sections extend by properness and are disjoint, so they
trivialize the ruled surface. The maps to the normalization
now define a morphism from a complete curve to the affine
variety of degree-$m$ morphisms $\PP^1\to\PP^1$, the complement
of the resultant hypersurface in $\PP^{2m+1}$. This morphism
is constant. The first mark has a finite set of possible
positions. Every other flag, projected to this constant
line, avoids the first mark and hence is constant too.
They are generically distinct, so the flagged map is
constant by separatedness. This covers multiple covers
as well as birational maps.
\end{proof}

\begin{theorem}\label{th:dim}
If $Y$ contains $V$, then $\dim Y=\dim e(Y)=k$.
Every component meeting $V$ has dimension $k$ or $k+1$.
In the latter case its evaluation image has dimension $k$,
and $Y\cap V$ is a union of curves.
If $k=3$, then $\bar V=\pi(V)$ is a whole irreducible
component of $\cB$ of its expected dimension two.
\end{theorem}
\begin{proof}
Suppose $Y$ contains $V$ and has positive-dimensional general
evaluation fiber. The first vertex is generically positive,
since a contracted first vertex can specialize only to a
contracted tree at the mark. Take a finite labeled gluing
space over $Y$ recording the generic first vertex with all
its incident flags. Keep a component dominating $Y$. Denote
its projective coarse space by $\widehat Y$ and the morphism
recording that pointed piece by $r_x$. The piece is allowed
to split on specialization. The gluing morphism is finite
on coarse spaces, since choices of the distinguished nodes
are finite and the marked pieces are stable.

\step{Complete curves in the fibers}
We need a proper family of pointed curves in $\widehat Y$
whose marked points cover $\widehat Y$ and whose members lie
in evaluation fibers. Cut down the fiber through a geometric
generic point to an integral curve, passing to a finite field
extension if necessary. Close its parameter in the pointed
Hilbert scheme, retaining the evaluation value. Containment
in the fiber is closed. The resulting family is flat of
positive degree, with geometrically integral general member.
To specialize, take a normal trait through the chosen parameter
with generic point in the good open. Stein factorization gives
connected special support. Since it has positive dimension,
a curve passes through the distinguished point.

First specialize the distinguished point over $V$. By (b)
the entire limit lies over $V$, where the fixed root gives
cotangent degree zero. A positive power of the line descends
to the coarse space, so flatness gives degree zero on general
members as well. By \cref{lem:rigid}, $r_x$ is constant along
each general curve. This persists on special supports by
flatness and the closed diagonal, comparing $r_x$ with its
value at the distinguished point.

\step{Move the second mark}
Choose a general $v\in V$, then move $c$ to a general position
$c'$ on its positive vertex, obtaining $v'$. We still have
$v'\in Y$. At $v$ the universal curve is smooth over $\cB$
since the mark is at a smooth position after forgetting it.
On a chart the component through $v$ therefore contains an
open set of this source component, hence contains its closure.

Specialize the pointed curves instead through a lift of $v'$.
There is a nonconstant curve through $v'$ in the evaluation
fiber with $r_x$ fixed. Finiteness of the gluing map ensures
nonconstancy in $\cA$. At $v'$ the piece recorded by $r_x$
contains the original root. Its unique outgoing position is
either an internal node of that fixed piece or one of its
fixed external flags. In either case the root with both flags
stays fixed along the curve. Cutting it off gives, up to
finite choices, a nonconstant curve in
\[
                  \cS^+=\M{2}{X}{s}_{\ev_1=y}
\]
with second evaluation constant through the far map of $v'$.

This is impossible. The underlying one-pointed far map is
general in the component $V_y$ of $\cS$ by \cref{lem:all}, away from all other
components. At a smooth position of the chosen vertex the
universal curve over this surface has dimension three.
Its component sweeps $W$ of dimension three by (c), so the
second evaluation is quasi-finite at a general such position.
One can make this choice after a finite labeling of vertices.
This proves generic finiteness for every $Y$ containing $V$,
and \eqref{eq:dim} gives the equality.

If $Y$ meets $V$ without containing it, (b) bounds the local
fiber dimension along $Y\cap V$ by one. Its lower bound
$\dim Y-\dim e(Y)$ and \eqref{eq:dim} give $\dim Y\le k+1$.
At equality $\dim e(Y)=k$ and every point of $Y\cap V$ lies
on a curve in that intersection.

For $k=3$ choose $Y$ containing $V$. At a general point of
$V$ the map $\pi$ is smooth of relative dimension one.
Thus $\pi(Y)$ is a component of dimension $k-1=2$ and
coincides with the surface $\bar V$.
\end{proof}

\section{Virtual degrees at isolated intersections}
\label{sec:stein}

Let $\cD_*$ be the connected component of
$\cD(t)=\cA\times_X\cE$ supported over $V$. Its reduced
support is $V\times T$ with the stack structures understood.
Indeed $(a_0,z)$ is isolated in $S\times_X X_t$ and the
inverse image is connected. Write $d_*=\deg[\cD_*]^\vir$.

Work near $a_0$ in $S$ and $z$ in $X_t$. All components
have dimension at most $k$ and $n-k$, respectively, by
properness, \cref{prop:terminaldim} and \eqref{eq:dim}. Regard $\epsilon$ for
cycle pushforward as mapping to its scheme image, whose
Chow groups agree with those of $X_t$. In top dimension
there are unique coefficients
\begin{equation}\label{eq:push}
 \rho_*[\cA]^\vir=\sum_D a_D[D],\qquad
 \epsilon_*[\cE]^\vir=\sum_G b_G[G].
\end{equation}
The sums use the components of dimensions $k$ and $n-k$
through the specified points. We allow a component with
zero coefficient. The map from $D$ to $X$ may have degree
greater than one.

\begin{proposition}\label{prop:stein}
With $I_{DG}$ the local diagonal multiplicity at $(a_0,z)$
of $D\times G\to X\times X$, one has
\begin{equation}\label{eq:degree}
 {\displaystyle d_*=\sum_D w_D a_D,\qquad
                      w_D=\sum_G b_G I_{DG}>0.}
\end{equation}
If a component $Y$ of dimension $k$ dominates $D$, then
$a_D>0$. There is at least one such $D$.
\end{proposition}
\begin{proof}
The cutting axiom gives the virtual class as the refined
diagonal pullback of the two virtual classes. Fixing $x$ on
the first factor leaves the normalization sequence unchanged
\cite[Axiom~III]{Beh}, \cite{BF}. Refined pullback commutes
with proper pushforward \cite[Theorem~6.2]{Ful}, \cite{Kre}.
Push forward by $\rho$ and $\epsilon$ to their images, then
restrict to the isolated point $(a_0,z)$. This gives
\eqref{eq:degree}, with stack degrees included in \eqref{eq:push}.
The Stein point $a_0$ separates the chosen component from the
others over $z$.

On the $n$-dimensional local ring of $D\times G$ the diagonal
ideal has $n$ generators and an isolated zero. Its refined degree
is the positive Hilbert--Samuel multiplicity of this parameter
ideal \cite[Chapters~4 and~7]{Ful}. No Cohen--Macaulay
hypothesis is needed.

At expected dimension the virtual multiplicity is the positive
scheme length, by the local complete intersection argument in
the proof of \cref{prop:fin}. In particular $b_G>0$ by
\cref{prop:terminaldim}.

If a $k$-dimensional component dominates $D$, its points
over a general geometric point of $D$ are isolated and avoid
the other components. The Stein fiber is connected, so it
contains no curve there. All contributions to $a_D$ are then
positive, with their stabilizer weights. A component containing
$V$ supplies such a $D$ by \cref{th:dim}.
\end{proof}

Thus $d_*>0$ if every component meeting $V$ has expected
dimension, even if these components are singular or nonreduced.
If the total degree at $t$ vanishes, some other connected
component has negative degree.

\subsection{Contributions from excess components}
\label{sec:cone}

To compute the remaining coefficients in \eqref{eq:degree},
represent the dual of the absolute obstruction theory on
$\cA$ with the first value fixed by
\[
    F_0\xrightarrow{u} F_1,\qquad
    \rk F_1=R,\quad \rk F_0=R+k,\qquad
    \Ob_{\cA}=\operatorname{coker}u .
\]
Such a presentation exists on the usual quotient of a
quasi-projective parameter scheme by a change of frame group
\cite{FP}. The condition at $x$ is closed and invariant.
Twisting by a linearized ample bundle and choosing a finite
invariant space of generators gives equivariant locally free
surjections. Resolve the complex and truncate at its Tor
amplitude.

Lift the intrinsic cone from $[F_1/F_0]$ to $F_1$ and denote
its cycle by $\sum_i m_i[C_i]$. The $C_i$ are integral cones
of dimension $R+k$, $m_i>0$, and
\[
                [\cA]^\vir=0^!_{F_1}\sum_i m_i[C_i]
\]
by \cite[Section~5]{BF}. Let $Z_i$ be the reduced closed
image on $\cA$ of $C_i$. Its image is closed because scalar
contraction gives the zero section over its projection.
The image under $\rho$ must be $D$ for the term to contribute
to $a_D$. In that case $\dim Z_i$ is $k$ or $k+1$ by
Theorem~\ref{th:dim}. One can apply the zero-section operation
on $Z_i$ and then push forward.

\begin{theorem}\label{th:cone}
The coefficient $a_D$ is a sum of the following terms.
\begin{resultparts}
\item For $\dim Z_i=k$ the term is
$m_i\deg(Z_i/D)>0$ with rational stack degree.
\item For $\dim Z_i=k+1$, take the geometric generic fiber
of $Z_i\to D$ and its integral curves $\Gamma$. On a smooth
projective finite cover $g:C\to\Gamma$ put
\[
              Q_C=(g^*\Ob_{\cA})/\Tor .
\]
After separating the geometric cone components, each contribution
has the form
\begin{equation}\label{eq:line}
       \lambda\,\deg L,\qquad \lambda>0,\qquad
       \Sym^d Q_C\twoheadrightarrow L,\qquad d\ge1 ,
\end{equation}
where the quotient is the homogeneous equation of a cone
hypersurface. The weight is the cone multiplicity, including
any geometric cycle multiplicity, divided by the degree of
the chosen cover over the stack curve.
\end{resultparts}
In particular all terms in \textup{(ii)} are nonnegative if
these obstruction bundles $Q_C$ are nef.
\end{theorem}
\begin{proof}
In (i) the cone has the full dimension of $F_1|_{Z_i}$, so
it is the whole bundle on supports. The zero section gives
$[Z_i]$.

In (ii) pass to the geometric generic point of the reduced
image $D$. Proper pushforward and zero-section pullback
commute with this flat restriction. We restrict the cycle
over $D$, so the original moduli space need not be flat
over the Stein scheme. It remains to compute a degree on a
proper curve.

The restricted cone has dimension $R$. Each geometric component
dominates a curve, since the original cone dominates $Z_i$ and
we are extending the generic field in characteristic zero.
Take a finite scheme cover of the stack curve and normalize a
dominating component \cite[Theorem~2.7]{EHKV}. On the smooth
projective curve $C$ write $p:F_1|_C\to C$. Pull the prime
cone back over the generic point of $\Gamma$ and take the
closures with their degrees. The resulting cycle pushes
to the cover degree times that prime cone. In particular
no vertical component needs to be added at a singular
point of $\Gamma$. Vertical primes of the original cycle
with $\dim Z_i=k$ were already counted in (i).

Each horizontal prime $P$ upstairs is a divisor in the
smooth total space of the bundle of rank $R$. Its ideal
is locally generated by a primitive homogeneous polynomial
of fiber degree $d\ge1$. Indeed over a discrete valuation
ring on $C$ one clears denominators in the generic equation
and removes the common power of the uniformizer. These
equations differ by units of the base, hence define a line
bundle $L$ with
\[
    \OO(P)=p^*L,\qquad
    \Sym^d(g^*F_1)\twoheadrightarrow L,\qquad
    0^!_{g^*F_1}[P]=c_1(L)\cap[C].
\]
Primitivity gives surjectivity even at the omitted fibers.
The last equality follows by intersecting the divisor
class with the zero section. It explains the sign in
\eqref{eq:line}.

Translations by the image of $F_0$ preserve the cone.
Over the generic point the additive group is connected
and preserves each prime component. It acts trivially
on the line of its equation, since it has no nontrivial
characters. Thus in characteristic zero the equation is
a polynomial on the quotient by $\im u$. It factors
through $\Sym^d Q_C$ everywhere, since the kernel of
$\Sym^d(g^*F_1)\to\Sym^d Q_C$ maps generically to zero
in the line bundle $L$. Dividing by the proper cover
degree proves (ii). Finally symmetric powers and quotients
of nef bundles are nef \cite[Chapter~6]{Laz}.
\end{proof}

For a smooth reduced fiber with one excess obstruction line,
if the cone is the kernel of projection to that line, the
contribution is the degree of the line itself. A positive
transverse length alone gives no information about this sign
(cf.~\cref{sec:lengths}).

\subsection{Specialization to the surface of remainders}
\label{sec:special}

Let $\mathfrak B$ be the following finite set of integral curves,
with reduced structures,
\begin{equation}\label{eq:list}
 \mathfrak B=
 \bigcup_{\substack{Y\cap V\ne\varnothing\\ \dim Y=k+1}}
         \{\text{irreducible components of }Y\cap V\}.
\end{equation}
Here and below $Y$ ranges over the irreducible components
of $\cA$. Finiteness and the assertion about dimension follow
from Theorem~\ref{th:dim}. For a coherent sheaf on such a curve
we test nefness after pullback to a smooth projective cover
and passage to the torsion-free quotient. Equivalently, we
test the degree of every line quotient on finite covers of
the normalization. We use projectivization in the quotient
convention.

\begin{theorem}\label{th:special}
If $d_*\le0$, there is a curve $L_0\in\mathfrak B$ and a map
from a smooth projective curve, finite onto $L_0$, on which
$\Ob_{\cA}$ has a line quotient of strictly negative degree.
Consequently, nefness on the curves of \eqref{eq:list}
implies $d_*>0$. If moreover $\deg[\cD(t)]^\vir=0$,
some other connected component has negative degree.
\end{theorem}
\begin{proof}
By Proposition~\ref{prop:stein} at least one summand in
\eqref{eq:degree} is positive. A nonpositive total requires
a negative coefficient and hence a negative term in
Theorem~\ref{th:cone}(ii). The sheaf $Q_C$ there is not nef.
After a further finite cover it has a negative line quotient.
Here $Z_i$ has dimension $k+1$ and equals an irreducible
component $Y$ of that dimension by Theorem~\ref{th:dim}.

Consider
\[
           \PP(\Ob_{\cA}|_Y)\longrightarrow Y
                             \xrightarrow{\rho}D .
\]
The quotient gives a curve of negative tautological degree
over the geometric generic point of $D$. Take a finite scheme
cover of $Y$ and pull back the projectivization. The resulting
scheme is projective since the cover is finite over the projective
coarse space. Lifting the curve multiplies degrees by a positive
factor.

The curve descends to a finite extension of the generic field.
Close its parameter in the relative Hilbert scheme over $D$.
By properness the closure meets the fiber over $a_0$. Flatness
preserves the tautological degree, so some component of the
limit has negative degree. It cannot lie over a point of the
cover, since the tautological line is ample on each projective
fiber. Its image in $Y$ is therefore a curve in
$\rho^{-1}(a_0)\cap Y$, hence a member of \eqref{eq:list}.
Normalization gives the required quotient. The last assertion
follows by summing the connected degrees.
\end{proof}

\step{A sufficient test on the far maps}
For a curve in $V$ label the root node after a finite cover,
let $b_+:C\to\cS^+$ record its two-pointed far map, and
let $b_0:C\to\cS$ forget $c$. There is a surjection
\begin{equation}\label{eq:far}
                    b_+^*\Ob_{\cS^+}\twoheadrightarrow
                    \Ob_{\cA}|_C .
\end{equation}
Here $\Ob_{\cS^+}$ includes the fixed evaluation at $y$.
First fix the entire two-flagged root and keep its node.
The resulting tangent complex is that of the far map with
incoming value fixed. Freeing the root adds a smooth tangent
space in degree zero since the root is free through $x$.
Allowing its node to smooth adds a line in degree zero.
Each operation induces a surjection on obstructions by
the normalization and smoothing sequences
\cite{Beh,BF}. These sequences hold
for the pulled back complexes on $C$. Formation of their
last cohomology sheaves commutes with pullback.

If the position of $c$ on the stabilized source is generically
smooth along $C$, one may test nefness on $b_0^*\Ob_{\cS}$
instead. Indeed the universal curve is a flat local complete
intersection morphism. Its compatible relative tangent complex
has degrees zero and one and its last cohomology on $C$ is
torsion in this case. Thus the map from the two-pointed to
the one-pointed obstruction sheaf is surjective with torsion
kernel. For a generically nodal position we keep the
two-pointed test.

\section{Obstructions at the attaching nodes}\label{sec:restore}

On a restoration curve $L_0$, keep $p$ as $c$ and attach
$(f,\theta)\in T$ at $q$ on the fixed rooted map $P_2$.
The terminal maps are birational and have trivial stabilizers.
Over the normalization $\wt T$ write $\tau:P\to\wt T$ for
the family of smooth sources, $\sigma$ for the marked section
and $F:P\to X$ for evaluation. Set
\[
     \ell=\sigma^*T_{P/\wt T},\qquad
     \mathcal H=R^1\tau_*F^*TX,\qquad
     L_q=T_q\operatorname{dom}(P_2).
\]
The last space is a fixed line on the flagged source,
also when $q$ comes from a trivalent insertion at a node.
Write
\begin{equation}\label{eq:partial}
 \begin{split}
   \partial_q:L_q\otimes\ell
        &\xrightarrow{\,dP_2|_q\otimes 1\,} T_zX\otimes\ell
                           \xrightarrow{\partial}\mathcal H,\\
   Q_q&=\big(\operatorname{coker}\partial_q\big)/\Tor .
 \end{split}
\end{equation}
The second arrow is the connecting map for a simple pole along $\sigma$.

\begin{proposition}\label{prop:terminal}
Every negative line quotient in \cref{th:special} over $L_0$
induces a negative line quotient of $Q_q$ after a finite cover. Thus
$L_0$ supplies no such quotient if $Q_q$ is nef, in
particular if $\partial_q$ is generically surjective.
\end{proposition}
\begin{proof}
After a common finite cover, a family over the restoration
curve is the gluing of $P_2$ and the tautological terminal
family. We suppress all pullbacks. Write $\Ob_{\rm cut}$
for the obstruction with the indicated node retained and
$O_2$ for the fixed obstruction space at $P_2$ in $\cA_2$.
Normalization and smoothing give right-exact sequences
\begin{align}
 T_zX\otimes\OO&\longrightarrow\Ob_{\rm cut}
       \longrightarrow(O_2\otimes\OO)\oplus\mathcal H
       \longrightarrow0,\label{eq:normalize}\\
 L_q\otimes\ell&\longrightarrow\Ob_{\rm cut}
       \longrightarrow\Ob_{\cA}|_{\wt T}
       \longrightarrow0.\label{eq:smooth}
\end{align}
For \eqref{eq:normalize} take the homotopy fiber of the
difference of the two evaluation maps on tangent complexes.
The first value $x$ is fixed on the remainder. The terminal
pointed source is smooth rational, so the terminal obstruction
is $\mathcal H$. For \eqref{eq:smooth} use the single
smoothing parameter $uv=\lambda$ at the node. The linear
part of the remainder becomes
$\lambda\,dP_2(\partial_u)/v$ on the other branch.
Thus projection of the smoothing map to $\mathcal H$ gives
\eqref{eq:partial} up to sign. This argument takes place
in families and allows jumping obstruction dimensions
\cite{Beh,BF}.

A map to a line bundle of negative degree kills every
constant vector space tensored with $\OO$. Composing the
negative quotient with \eqref{eq:smooth} therefore kills
the first term of \eqref{eq:normalize}, then the constant
summand in its last term. The remaining surjection from
$\mathcal H$ kills $\im\partial_q$ and torsion, proving
the assertion. The same reasoning applies after any finite
cover by right exactness.
\end{proof}

The same argument applies with $p$ and $q$ interchanged.
If $\mathcal H$ has generic rank one, the only possible
negative contribution detected at $q$ requires both
$\deg(\mathcal H/\Tor)<0$ and $\partial_q=0$ generically.
The derivative of a contracted twig vanishes. At an immersed
position the principal part can still vanish, so that
immersion of the remainder alone does not settle the sign.

\subsection{The terminal curve}\label{sec:surface}

Assume in this subsection that $n=k+2$, that every member of $T$
is an immersion and that $h^1(f^*TX)\le1$ for all of them.
The numerical equality is automatic for $n=5$, while the
two conditions on maps are additional. We first show that the curve
$T$ is smooth, the full fiber at $z$ is smooth along $T$,
and each member has splitting
\begin{equation}\label{eq:splitting}
 f^*TX=\OO(2)\oplus\OO(1)\oplus\OO(-1)^{k-1}\oplus\OO(-2).
\end{equation}
In particular $h^1=1$. Indeed, let $P_+$ be the sum of the positive
splitting degrees and let $a_-$ count negative summands.
The tangent dimension of the pointed fiber at a member
$(f,\theta)$ is $h^0(f^*TX(-\theta))-2=P_+-2$,
after dividing by automorphisms fixing the mark.
It is at least one. The immersion gives a subbundle
$\OO(2)\subset f^*TX$. There must be at least two positive
summands, since a map into a single positive summand of
degree $P_+\ge3$ would vanish somewhere. Thus $a_-\le k$.
Using $d_t=2-k$ we get
\[
 1\ge h^1(f^*TX)=P_++k-2-a_-\ge1 .
\]
Equality forces $P_+=3$, $a_-=k$ and \eqref{eq:splitting}.
The tangent dimension of the fiber is one at every point,
so it is smooth. The differential of $f$ identifies the
tangent bundle of its source with the degree-two summand.

Write $g$ for the genus of $T$. The tangent line at the mark
defines
\[
   \xi:T\longrightarrow\PP_{\rm lines}(T_zX),\qquad
   l=\deg\xi^*\OO(1)=-\deg\ell .
\]
At every point the differential of $\xi$ is nonzero. Indeed,
the tangent to the fixed-value fiber is represented by a nonzero
normal section of the $\OO(1)$ summand vanishing at the mark.
Its first derivative there is nonzero. If the image were a line,
Riemann--Hurwitz would give an isomorphism onto it.

In that case $T\simeq\PP^1$. The line bundle $\OO_P(\sigma)$
has degree one on each fiber, so $P$ is a ruled surface.
The derivative at the mark identifies the normal bundle of
$\sigma$ with $\xi^*\OO(-1)$. Thus $\sigma^2=-1$, and $P$ is
$\mathbb F_1$ with its minimal section. Contracting $\sigma$
gives the plane, with the fibers forming a pencil of lines
\cite{Beau}.

Since $F$ sends $\sigma$ to $z$, it descends to the plane.
Indeed, the contracted graph projects finitely and birationally
to the normal plane. The descended map pulls a very ample
divisor back to a divisor of positive degree on lines, hence
is finite onto its image. All lines give maps of class $t$,
and only finitely many can have the same image. Varying the
line and a mark therefore gives a three-dimensional family
of pointed maps meeting $T$, contrary to the bound $n-k=2$
in \cref{prop:terminaldim}.

Thus $l\ge2$. By \eqref{eq:splitting},
$H^1(f^*TX(\theta))=0$, so $\partial$ in \eqref{eq:partial}
is everywhere surjective. We obtain a line quotient and
its classifying map
\begin{equation}\label{eq:dual}
 T_zX\otimes\OO_T\twoheadrightarrow
 J=\mathcal H\otimes\ell^\vee,\qquad
 \eta:T\longrightarrow \PP_{\rm lines}(T_z^*X),\qquad
 j=\deg J\ge0 .
\end{equation}
The covector at $f$ kills the summands of degree at least
$-1$ at the mark. In particular it kills the tangent line
of $f$ and its first variation. The map $\eta$ need not be
the full projective dual of the curve of directions.

\begin{theorem}\label{th:dual}
A negative quotient detected at a restoration at $q$ requires
\begin{equation}\label{eq:negative}
        j<l,\qquad
        dP_2|_q(L_q)\ \subseteq\ \bigcap_{f\in T}\ker\eta(f).
\end{equation}
Let $m$ be the generic scheme multiplicity of the unpointed
terminal component traced by $T$. Then $m\ge2$ and there is
an effective divisor $\Delta$ on $T$ such that
\begin{equation}\label{eq:balance}
   j-l=\deg\mathcal H=m(2-2g-l)+\deg\Delta .
\end{equation}
If the reduced unpointed germ at every point of this family
is just the smooth branch traced by $T$, then $\Delta=0$.
If $\xi$ has image a conic, no restoration curve supplies
the negative quotient of Theorem~\ref{th:special}. Under
the single smooth branch assumption above,
the only numerical possibilities for a negative quotient
at a restoration are
\[
 \begin{array}{ccccc}
 \toprule
 g&l&m&j&\deg\mathcal H\\
 \midrule
 0&3&2&1&-2\\
 0&3&3&0&-3\\
 0&4&2&0&-4\\
 \bottomrule
 \end{array}
\]
Each row still requires the second condition in
\eqref{eq:negative}.
\end{theorem}
\begin{proof}
The first assertion follows from
Proposition~\ref{prop:terminal} and \eqref{eq:dual}. In fact
$\mathcal H$ is a line bundle. A generically nonzero
$\partial_q$ kills its torsion-free quotient, while if
$\partial_q$ vanishes then $Q_q=\mathcal H$.

\step{The normal tangent line}
Let $M=\M{0}{X}{t}$ and $\iota:T\to M$ forget the mark.
Along $T$ the tangent space of $M$ is $H^0(N_f)$ of dimension
two, where $N_f$ is the normal bundle of the immersion.
The degree-one summand of $N_f$ is its canonical maximal
subline. The tangent to $T$ maps isomorphically onto the
one-dimensional space of normal sections vanishing at
$\theta$. Indeed the kernel of forgetting the mark is zero
on the fixed-value fiber by immersion. In particular
$\iota$ is locally an immersion on the specified formal
branch. Put
\[
       K=\mathcal T_{\iota}/T_T,
\]
where $\mathcal T_{\iota}$ denotes degree-zero cohomology of the
tangent complex \emph{after restriction to $T$}. The ranks
are constant there. Evaluation identifies $K$ with the
degree-one normal summand at $\theta$. Differentiating the
vanishing sections at the mark gives an isomorphism
$T_T\simeq\ell^\vee\otimes K$, since each vanishes simply.
Thus $K\simeq T_T\otimes\ell$.

\step{The equation along the branch}
The universal curve is smooth near the marked maps, so
\cref{prop:terminaldim} gives dimension one for every local
component of $M$. This equals the virtual dimension. As in
\cref{prop:stein}, $M$ is locally a complete intersection.
The standard obstruction theory maps isomorphically to the
cotangent complex. Indeed, on derived fibers the map is an
isomorphism on $h^0$ and a surjection on $h^{-1}$. The two
complexes have equal rank, so the surjection is an isomorphism.

The embedding dimension is two. In a minimal completed
presentation choose coordinates $u,v$ on the smooth
surface with the given smooth branch $v=0$. A local
equation is
\[
                 F_M(u,v)=v^m h(u,v),\qquad h(u,0)\not\equiv0.
\]
Here $m$ is the multiplicity at the generic point of this
branch. It is at least two, since the tangent dimension is
two on the entire branch. The factor $h$ allows other
branches through a special point.

On $T$ the equation line is $\mathcal H^\vee$. To see this,
the differential of the equation is zero on the branch,
and the degree-one part of the tangent complex is dual to
the conormal of the hypersurface. The stable-map description
of this obstruction is $R^1\tau_*F^*TX$ because the source
is smooth rational. Taking the first possibly nonzero
normal term of the equation gives a homomorphism
\[
       \mathcal H^\vee\longrightarrow (K^\vee)^{\otimes m},
                    \qquad F_M\longmapsto h(u,0)\,v^m .
\]
This map is independent of the presentation. By the formal
inverse function theorem, an isomorphism of minimal presentations
lifts to a coordinate change preserving the branch. It multiplies
the equation by a unit. Modulo the next power of the branch
ideal, these changes give precisely the transition functions
of the two lines. The local analytic maps thus glue and are
algebraic by projectivity of $T$. The dual map is generically
nonzero. Writing $\Delta$ for its zero divisor gives
$\mathcal H\simeq K^{\otimes m}\otimes\OO_T(\Delta)$ and
hence \eqref{eq:balance}. If the reduced germ consists of
one smooth branch, $h$ is a unit.

\step{Numerical possibilities}
An immersion onto a conic is unramified over its smooth
rational image and has degree one. Hence $g=0$ and $l=2$,
so \eqref{eq:balance} is nonnegative even with other branches.
When $\Delta=0$, negativity and $j\ge0$ require
$0<m(l+2g-2)\le l$. Since $l,m\ge2$, one must have $g=0$,
$l\ge3$ and $(m-1)(l-2)\le2$. This gives exactly the table.
\end{proof}

\step{A linear span test}
In the table let $H_\eta=\bigcap_{f\in T}\ker\eta(f)$.
It contains the span of the tangent directions $\xi(T)$.
For $j=0$ this follows from constancy of $\eta$. For $j=1$
the map $\eta$ parametrizes a pencil. Locally lift the
direction and covector to $v(s),a(s)$ with parameter $s$.
Then $a(s)v(s)=a(s)v'(s)=0$, hence $a'(s)v(s)=0$.
At a general point $a,a'$ span the pencil, proving the
claim by closure. Thus in the first row $H_\eta$ has
codimension two and in the other two rows it has
codimension one. If the terminal directions together
with the derivative at $q$ span $T_zX$, the negative
quotient is excluded in all three rows.

\subsection{Persistence of a terminal node}
\label{sec:persist}

There is a stronger test if an excess component meets $V$
only along restoration curves. We return to arbitrary
$n$ as in Section~\ref{sec:input}.

\begin{proposition}\label{prop:persist}
Let $Y$ have dimension $k+1$ and meet $V$. Suppose every
curve of $Y\cap V$ is a restoration curve. Then the general
member of $Y$ retains a $t$-end excluding both marks.
If one of these curves comes from a switch with both orders
in $V$, cutting this end gives a $k$-dimensional family
$D_q$ in $\cA_2$, through the corresponding $P_2$, such that
\begin{equation}\label{eq:Dq}
             \dim\ev_p(D_q)=k,\qquad \ev_q(D_q)\subset Z_t .
\end{equation}
Here $p$ denotes the retained mark and $q$ the attaching flag.
When $z$ is isolated in $Z_t$, the second value is identically
$z$, and $Y$ is the image of $D_q\times T$ under gluing on
reduced supports.
\end{proposition}
\begin{proof}
Consider the divisor operation $\delta_t$ for all cuts of
class $t$ disjoint from both marks. It carries the canonical
section pulled from the stack of class-labeled prestable
curves \cite{BS}. Locally its equation is the product of
the corresponding node parameters. Along a single persistent
node the line restricts to the tensor product of the two
branch tangent lines, by the equation $uv=\lambda$.

At every restoration in question this is the only such
$t$-cut. This follows from \cref{lem:all}. Thus on each restoration the degree
of $\delta_t$ is strictly negative. The remainder is fixed
and the terminal tangent line $\ell$ has negative degree
by \eqref{eq:energy}, since the varying birational images
sweep a surface.

Take a geometric general fiber curve of $Y\to\rho(Y)$
through a general point of $Y$. Specialize it over $a_0$
using the relative Hilbert scheme as in
Theorem~\ref{th:special}, this time on a finite scheme cover
of $Y$ itself. Every curve in the limit is finite over a
restoration curve, so the total degree of the line is
strictly negative. Hence the canonical section vanishes
on the general fiber curve. Varying the general point
proves persistence on $Y$.

Label the cut in a component of the gluing incidence
dominating $Y$, hence mapping onto it. At the specified
restoration the cut is unique, so this component lies over
$P_2$ there. Let $D_q$ be its closed image in $\cA_2$.
It lies in $\ev_q^{-1}(X_t)$. By double isolation at
$P_2$, evaluation at $p$ on $D_q$ is quasi-finite there.
Thus $\dim D_q=\dim e(Y)=k$. Gluing is finite on supports,
so the generic fiber after cutting and projecting to
$D_q$ has dimension one. This proves \eqref{eq:Dq} by
properness of terminal evaluation. If $z$ is isolated in
$Z_t$, irreducibility gives $\ev_q(D_q)=\{z\}$. The cut
family is then closed in $D_q\times T$ and has the same
dimension, proving the last assertion.
\end{proof}

\begin{theorem}\label{th:hyperplane}
Assume the hypotheses of Section~\ref{sec:surface} and
Proposition~\ref{prop:persist}, including a switch with
both orders. Put $D=\rho(Y)$. A negative cone term with
$Z_i=Y$ in Theorem~\ref{th:cone} has fiber degree one
as a polynomial. Up to the positive weight and the
degree of the chosen cover of $T$, its contribution
is exactly $j-l$. Moreover
\begin{equation}\label{eq:allq}
        dR|_q(T_q\operatorname{dom}R)
                 \subseteq\bigcap_{f\in T}\ker\eta(f)
                      \quad\text{for every }R\in D_q .
\end{equation}
In particular a single remainder in this moving family
failing \eqref{eq:allq} excludes a negative term from $Y$.
\end{theorem}
\begin{proof}
Here $z$ is isolated in $Z_t$ by \cref{prop:terminaldim}.
By Proposition~\ref{prop:persist} the geometric generic
fiber curves, after labeling and finite cover, have
a fixed remainder $R$ and a varying terminal map over $T$.
Indeed there are only finitely many possibilities for
$R$ over a general value of $e$ by \eqref{eq:Dq}.
The argument of Proposition~\ref{prop:terminal} applies
over this field. For a negative term, $Q_C$ is not nef,
so the smoothing map to $\mathcal H$ must vanish and
$\deg\mathcal H<0$. This gives \eqref{eq:allq} at the
generic remainder, and the condition is closed by the
universal derivative at the flagged point.

On a cover of this curve let $H_C$ be the pullback of
$\mathcal H$. There is a surjection $Q_C\to H_C$, since
the smoothing map projects to zero there. Its kernel $N$
is nef. In fact before allowing smoothing the kernel in
\eqref{eq:normalize} of projection to $H_C$ is an extension
of a constant bundle by a quotient of a constant bundle.
After smoothing and removing torsion the new kernel is a
quotient of that extension. This proves nefness by the
line quotient test on finite covers.

Let $\Sym^d Q_C\to L$ be the primitive equation of a
negative prime in \eqref{eq:line}. Its restriction to
$\Sym^d N$ is zero since $\deg L<0$. On the generic
fiber the hypersurface therefore contains the hyperplane
given by $Q_C\to H_C$ pulled back to $F_1$. An integral
hypersurface containing a hyperplane equals that hyperplane.
Thus $d=1$, and the primitive equation identifies $L$
with $H_C$ everywhere on the smooth curve. This proves
the asserted contribution.
\end{proof}

\section{Local equations and multiplicities}\label{sec:algebra}

Assume the hypotheses of \cref{th:hyperplane}, with $j<l$
and \eqref{eq:allq}. Projection to the terminal obstruction
line singles out a hyperplane. To decide whether it occurs
in the cone, we study the equations of $\cA$ at the generic
point of $Y$.

\step{The transverse local ring}
Work on an \'etale chart, with a finite extension for the
labeling if needed. Embed in a smooth ambient space, removing
independent linear equations at the generic point of $Y$.
Localizing the ambient space there gives a regular local
ring $(R_0,\fm,K_0)$ of dimension $c$ and a primary ideal
$I$ defining the generic Artin ring. Here $c$ is the
embedding dimension of that Artin ring. For $c>0$ we have
$I\subseteq\fm^2$. In characteristic zero the linear
equations can be removed on a dense open of the smooth
reduction by cutting the ambient space by their smooth
common zero set.

With this minimal embedding the obstruction theory gives
$c+1$ generators of $I$, possibly redundant. Indeed, remove
contractible pairs in the complex near the generic point.
The degree-zero term of the obstruction theory then maps
isomorphically to ambient differentials there, since the
embedding is minimal. The degree-minus-one term surjects
onto $I/I^2$ by the obstruction theory axioms. Its rank is
$(k+1+c)-k=c+1$. Lift the generators and use Nakayama's
lemma. The local cone is the usual normal cone in this
presentation, up to the common vector bundle factor in
a change of resolution \cite[Sections~3 and~5]{BF}.
Choose coordinates so that its projection onto the terminal
obstruction line is the last coordinate on the reduced
generic fiber. Write the resulting equations as
\[
                   I=(u_1,\ldots,u_c,h).
\]
Only the indicated linear functional on the obstruction
space is prescribed. In particular $h$ need not be a
separate defining equation of the unpointed terminal space.

If $c=0$, the cone is the reduced origin in a one-dimensional
obstruction space, so the hyperplane occurs with multiplicity
one. If $c=1$, the ideal is principal in a discrete valuation
ring. The cone is a line over $R_0/I$. Its support is the
candidate hyperplane precisely when
$\ord(h)>\ord(u_1)$, where $\ord(0)=+\infty$. In this case
the generic length of that line is $\len(R_0/I)=\ord(u_1)$.

\step{Multiplicity of the negative term}
For general $c$, let $\mu_Y^-$ be zero if the negative
hyperplane is absent. If present, it is the length of
$\gr_I R_0$ localized at the generic prime of that hyperplane.
This length retains the Artinian base. Taking the length
only in the special fiber algebra could lose a factor,
as already seen for $c=1$.

For a component satisfying the hypotheses above, write
$\delta_Y$ for the generic degree of the remainder family
$D_q$ over $D=\rho(Y)$, with stack weights. To define this
map, glue any fixed terminal member. Its Stein value is
independent of the member since $T$ is connected and $\nu$
is finite. Over a general value, $\ev_p$ is quasi-finite
on $D_q$. The unique cut at the special restoration implies
uniqueness on a dense open of $Y$. Indeed a second disjoint
cut would specialize to a different cut, by properness of
the space recording two edges. Thus generically the gluing
identifies $D_q\times T$ with $Y$ on supports, including
the stabilizers of the remainder. The terminal stabilizers
are trivial. The sum of the negative terms from $Y$ in
$d_*$ is exactly
\begin{equation}\label{eq:weight}
                -\,w_D\,\delta_Y\,\mu_Y^-\,(l-j).
\end{equation}
This follows from Theorem~\ref{th:hyperplane} by summing
over the geometric generic remainder points. A common
vector bundle factor does not change the generic length.
The quantity in \eqref{eq:weight} counts the negative
terms alone. Positive terms, including those over proper
subsets of $Y$, still enter \eqref{eq:degree}.

\subsection{Two lengths and a multiplicity}\label{sec:lengths}

Two lengths detect the hyperplane. A characteristic polynomial
gives its multiplicity. Assume $c\ge1$. Complete $R_0$ and
choose a coefficient field $K_0$. Completion preserves the
graded pieces since $I$ is primary. Choose general linear combinations
$v_1,\ldots,v_c$ of the generators of $I$, with
$v_1,\ldots,v_c,h$ an invertible change of the list of
generators. Write $J_0=(v_1,\ldots,v_c)$. For $c-1$ general
linear combinations $w_1,\ldots,w_{c-1}$ of the $v_i$, put
\begin{equation}\label{eq:two}
       E=\len R_0/J_0,\qquad
       E_h=\len R_0/(w_1,\ldots,w_{c-1},h).
\end{equation}
Allow $E_h=+\infty$ when the second ideal is not primary
to the maximal ideal. For $c=1$ the list of $w_i$ is empty.

\begin{theorem}\label{th:det}
We have $E_h\ge E$. Under the hypotheses of \cref{sec:algebra},
the negative hyperplane occurs if and only if $E_h>E$.
To compute its multiplicity, put
$A=K_0[[v_1,\ldots,v_c]]$ and write
\[
      \det(S\,\mathrm{id}-m_h\mid R_0)
                  =S^E+\sum_{i=1}^E b_i(v)S^{E-i},
\]
where $m_h$ is multiplication by $h$. Each $b_i$ has order
at least $i$ in $v$. Write $b_{i,i}(V)$ for its part of
degree $i$ in independent variables $V_1,\ldots,V_c$.
Then
\begin{equation}\label{eq:char}
 {\displaystyle
       \mu_Y^-=\ord_{S=0}\left(S^E+
                \sum_{i=1}^E b_{i,i}(V)S^{E-i}\right)}
 \quad\text{over } K_0(V_1,\ldots,V_c).
\end{equation}
In particular $0\le\mu_Y^-\le E$.
\end{theorem}
\begin{proof}
\step{A finite projection}
The projectivized closed fiber of the cone has dimension
$c-1$ in $\PP^c$. The center of the $c$ general linear forms
is a point outside it, also chosen off the candidate hyperplane.
Thus the quotient of the special fiber algebra by these forms
is zero in sufficiently high degree. Nakayama's lemma gives
$I^{r+1}=J_0 I^r$ for some $r$. In particular $J_0$ is a
parameter ideal. Completeness gives finiteness of $R_0$ over
the power series ring in the parameters by lifting a basis
modulo $J_0$ and expanding successively. The map from that
ring is injective by dimension. The parameters are a regular
sequence in the regular local ring $R_0$, so $R_0$ is free
over $A$ of rank $E$. For example the Koszul complex gives
vanishing of the first Tor with the residue field, so a
minimal set of $A$-generators is a basis.

\step{Degenerating the multiplication operator}
Use an indeterminate $t'$ and the extended Rees rings
\[
  B_0=A[t',v_1/t',\ldots,v_c/t'],\qquad
  B_1=R_0[t',I/t'].
\]
The reduction equality above gives a finite extension
$B_0\subset B_1$ by using generators of powers through $r$.
Both are domains. Modulo $t'$ the rings become
$K_0[V_1,\ldots,V_c]$ and $\gr_I R_0$, respectively, where
$V_i$ is the class of $v_i/t'$. Localize $B_0$ at the
prime $(t')$. It is a discrete valuation ring, since its
maximal ideal is generated by $t'$. The localized $B_1$
is a finite torsion-free module there, hence free of rank
$E$ as seen after inverting $t'$.

The characteristic polynomial of multiplication by $h/t'$
on this lattice has coefficients $b_i(v)/(t')^i$.
For $b\in A$ the valuation at $(t')$ equals the order in
$v$, since the first nonzero homogeneous part survives in
$K_0(V)$. This proves the asserted order bounds and gives
the polynomial in \eqref{eq:char} after reduction. It is
the characteristic polynomial of the last coordinate on
\[
         (\gr_I R_0)\otimes_{K_0[V]}K_0(V).
\]
In this finite algebra the part supported at last coordinate
zero has residue field $K_0(V)$, since the remaining
coordinates are the $V_i$ and the base $R_0/I$ has residue
field $K_0$. Its dimension over that field equals its
length. It is exactly the generic local algebra of the
candidate hyperplane when that prime occurs, and zero
otherwise. This proves \eqref{eq:char} by the generalized
zero eigenspace decomposition.

\step{The two lengths}
Restrict $m_h$ to the general formal line cut out by the
$w_i$. Over its discrete valuation ring the cokernel has
length $E_h$, equal to the order of the determinant by
elementary divisors. A general line preserves the order of
$b_E$, so $E_h=\ord b_E\ge E$, with both orders infinite
if $b_E=0$. Strict inequality means $b_{E,E}=0$, precisely
the vanishing of the constant term in \eqref{eq:char}.
\end{proof}

\step{A local example}
The jump of length need not equal the coefficient of
the prime. Take $R_0=K_0[[x_1,x_2]]$ with
\[
   I=(x_1^2,x_2^3,x_1x_2),\quad h=x_1^2,\quad
   v_1=x_1^2-x_1x_2,\qquad v_2=x_2^3-x_1x_2 .
\]
The relation $(x_1^2)^3(x_2^3)^2=(x_1x_2)^6$ puts the
projective special fiber inside $U^3V^2=0$ in the original
coordinates. Thus the center $[1:1:1]$ is allowed.
Factoring $v_1=x_1(x_1-x_2)$ gives $E=3+2=5$ by intersecting
the two lines with $v_2=0$. Modulo $x_1^2$ a general
combination has restriction a nonzero multiple of $x_2^3$
on $x_1=0$, so $E_h=6$.

For the multiplicity, $S=h$ satisfies
\[
                 (S-v_1)^6-S^3(S-v_1+v_2)^2=0 .
\]
It generates the generic field extension, since it recovers
$x_1x_2$ and $x_2^3$, hence $x_2$ and $x_1$. The two
variables generate $R_0$ over $A$ by finiteness and
Nakayama's lemma. Thus the characteristic polynomial has
degree five and divides the displayed monic polynomial.
The remaining linear factor is a unit at the origin, as
reduction modulo $(v_1,v_2)$ gives $S^5(S-1)$ and $h$
is nilpotent on the special parameter fiber. The degree-five
part in \eqref{eq:char} is $S^3(S-V_1+V_2)^2$. Therefore
$\mu_Y^-=3$ although $E_h-E=1$. This is an example of the
local algebra only. No realization as a stable-map germ
is assumed.

\subsection{Positivity of the connected degree}

In dimension five, \cref{prop:terminaldim} gives $k=3$.
A nonpositive connected degree therefore requires a
four-dimensional component of the two-marked space meeting
the surface. If all intersection curves are restoration
curves and the hypotheses of \cref{sec:surface} hold, each
negative term satisfies \eqref{eq:allq}. For a single smooth
branch of the reduced unpointed space, \cref{th:dual} leaves
three numerical possibilities. In each case the corresponding
prime must occur in the cone, with weight given by \eqref{eq:weight}.

The criterion below concerns a fixed splitting. We have
not shown that every negative component admits two such
attachments or that every curve in \eqref{eq:list} is a
restoration curve.
Passing to a label of smaller ample degree may also destroy
a nonzero pairing with a given divisor. The proofs of
\cref{thm:fano,thm:point,thm:semi} use none of these
attachment hypotheses.

\Needspace{18\baselineskip}
\begin{corollary}\label{cor:short}
Assume \textup{(a)--(d)} of \cref{sec:positions}. Either of the
following conditions implies $d_*>0$.
\begin{resultparts}
\item For each restoration curve in \eqref{eq:list}, the bundle
$Q_q$ in \eqref{eq:partial} is nef, with $q$ chosen as the
restored flag. On every other curve in the list, the
obstruction sheaf of $\cA$ is nef in the sense of
\cref{sec:special}.
\item The hypotheses of \cref{sec:surface} hold and every
intersection curve in \eqref{eq:list} is a restoration curve.
For each component $Y$ of dimension $k+1$ meeting $V$ with
$j<l$ and \eqref{eq:allq}, assume $c\ge1$ and $E_h=E$ in
\eqref{eq:two}.
\end{resultparts}
If in addition $\deg[\cD(t)]^\vir=0$, some other connected
component at $t$ has negative virtual degree. Consequently, if the total degree vanishes and $b$ has
least $H$-degree among labels with negative connected degree
for $\beta$, neither condition can hold.
\end{corollary}
\begin{proof}
In (i) apply \cref{th:special,prop:terminal}. In (ii),
\cref{th:hyperplane} restricts every negative term to the
specified hyperplanes and \cref{th:det} excludes each of
these primes. The positive term of \cref{prop:stein} remains.
The last assertions follow by summing the connected degrees
and using $b=r+2t$ with $r,t$ effective and nonzero, so
$H\cdot t<H\cdot b$.
\end{proof}

\begingroup\small\raggedright

\endgroup

\begin{thebibliography}{99}
\setlength{\itemsep}{4pt}\setlength{\parsep}{0pt}
\bibitem{BS} Y.~Bae and J.~Schmitt, \emph{Chow rings of stacks
of prestable curves I}, \arx{2012.09887}.

\bibitem{Beau} A.~Beauville, \emph{Complex Algebraic Surfaces},
second edition, London Mathematical Society Student Texts 34,
Cambridge University Press, 1996.

\bibitem{Beh}
K.~Behrend,
\href{https://doi.org/10.1007/s002220050132}{\emph{Gromov--Witten invariants in algebraic geometry}},
Invent. Math. \textbf{127} (1997), no.~3, 601--617.

\bibitem{BF}
K.~Behrend and B.~Fantechi,
\href{https://doi.org/10.1007/s002220050136}{\emph{The intrinsic normal cone}},
Invent. Math. \textbf{128} (1997), no.~1, 45--88.

\bibitem{Cam}
F.~Campana,
\href{https://doi.org/10.24033/asens.1658}{\emph{Connexit\'e rationnelle des vari\'et\'es de Fano}},
Ann. Sci. \'Ecole Norm. Sup. (4) \textbf{25} (1992), no.~5, 539--545.

\bibitem{CC}
D.~Chen and I.~Coskun, with an appendix by C.~Crissman,
\href{https://arxiv.org/abs/0905.2947}{\emph{Towards Mori's program for the moduli space of stable maps}},
Amer. J. Math. \textbf{133} (2011), no.~5, 1389--1419.

\bibitem{CDJ}
B.~Chen, C.-Y.~Du, and F.~Jiang,
\emph{GW-ideals, symplectic blowups and rational connectedness},
preprint, \arx{2612.25990} (2026).

\bibitem{CCIT} T.~Coates, A.~Corti, H.~Iritani and H.-H.~Tseng,
\href{https://arxiv.org/abs/1310.4163}{\emph{A mirror theorem for toric stacks}},
Compos. Math. \textbf{151} (2015), 1878--1912.

\bibitem{EHKV} D.~Edidin, B.~Hassett, A.~Kresch and A.~Vistoli,
\emph{Brauer groups and quotient stacks}, \arx{math/9905049}.

\bibitem{Ful} W.~Fulton, \emph{Intersection Theory}, second
edition, Springer, 1998.

\bibitem{FP}
W.~Fulton and R.~Pandharipande,
\href{https://arxiv.org/abs/alg-geom/9608011}{\emph{Notes on stable maps and quantum cohomology}},
in \emph{Algebraic Geometry, Santa Cruz 1995}, Proc. Sympos. Pure Math.,
vol.~62, Part~2, Amer. Math. Soc., Providence, RI, 1997, 45--96.

\bibitem{Kol98}
J.~Koll\'ar,
\href{https://arxiv.org/abs/alg-geom/9607016}{\emph{Low degree polynomial equations: arithmetic, geometry and topology}},
in \emph{European Congress of Mathematics} (Budapest, 1996), vol.~I,
Progr. Math., vol.~168, Birkh\"auser, Basel, 1998, 255--288.

\bibitem{KRC}
J.~Koll\'ar,
\emph{Rational Curves on Algebraic Varieties},
Ergeb. Math. Grenzgeb. (3), vol.~32, Springer, Berlin, 1996.

\bibitem{KMM}
J.~Koll\'ar, Y.~Miyaoka, and S.~Mori,
\href{https://doi.org/10.4310/jdg/1214453188}{\emph{Rational connectedness and boundedness of Fano manifolds}},
J. Differential Geom. \textbf{36} (1992), no.~3, 765--779.

\bibitem{KMgw}
M.~Kontsevich and Yu.~Manin,
\href{https://arxiv.org/abs/hep-th/9402147}{\emph{Gromov--Witten classes, quantum cohomology, and enumerative geometry}},
Comm. Math. Phys. \textbf{164} (1994), no.~3, 525--562.

\bibitem{Kre} A.~Kresch, \emph{Cycle groups for Artin stacks},
Invent. Math. \textbf{138} (1999), 495--536, \arx{math/9810166}.

\bibitem{Laz} R.~Lazarsfeld, \emph{Positivity in Algebraic
Geometry II}, Springer, 2004.

\bibitem{LT}
J.~Li and G.~Tian,
\href{https://arxiv.org/abs/alg-geom/9712035}{\emph{Comparison of algebraic and symplectic Gromov--Witten invariants}},
Asian J. Math. \textbf{3} (1999), no.~3, 689--728.

\bibitem{MS}
D.~McDuff and D.~Salamon,
\emph{$J$-Holomorphic Curves and Symplectic Topology},
2nd ed., Amer. Math. Soc. Colloq. Publ., vol.~52,
Amer. Math. Soc., Providence, RI, 2012.

\bibitem{OAI}
OpenAI,
\href{https://github.com/openai/math/blob/main/preprints/The-Generalized-Mukai-Conjecture-September-24-2026/article.pdf}{\emph{The generalized Mukai conjecture}},
GitHub preprint, September~24, 2026.

\bibitem{Rua}
Y.~Ruan,
\href{https://journals.tubitak.gov.tr/math/vol23/iss1/10/}{\emph{Virtual neighborhoods and pseudo-holomorphic curves}},
Turkish J. Math. \textbf{23} (1999), no.~1, 161--231.

\bibitem{Sie}
B.~Siebert,
\emph{Gromov--Witten invariants of general symplectic manifolds},
preprint, \arx{dg-ga/9608005} (1996).

\bibitem{SieC}
B.~Siebert,
\href{https://doi.org/10.5802/aif.1737}{\emph{Algebraic and symplectic Gromov--Witten invariants coincide}},
Ann. Inst. Fourier (Grenoble) \textbf{49} (1999), no.~6, 1743--1795.

\bibitem{Sta}
J.~M.~Starr,
\emph{Symplectic invariance of rational surfaces on K\"ahler manifolds},
preprint, \arx{1803.06412} (2018).

\bibitem{Tausik}
N.~Tausik,
\emph{Gromov--Witten nonvanishing and symplectic deformations of toric varieties},
preprint, \arx{2611.13422} (2026).

\bibitem{Tian}
Z.~Tian,
\href{https://doi.org/10.1215/00127094-1548398}{\emph{Symplectic geometry of rationally connected threefolds}},
Duke Math. J. \textbf{161} (2012), no.~5, 803--843.

\bibitem{Tian4}
Z.~Tian,
\href{https://doi.org/10.1515/crelle-2013-0005}{\emph{Symplectic geometry and rationally connected 4-folds}},
J. Reine Angew. Math. \textbf{698} (2015), 221--244.

\bibitem{TZ}
Z.~Tian and H.~R.~Zong,
\href{https://doi.org/10.1112/S0010437X13007549}{\emph{One-cycles on rationally connected varieties}},
Compos. Math. \textbf{150} (2014), no.~3, 396--408.

\bibitem{Vis}
A.~Vistoli,
\emph{Intersection theory on algebraic stacks and on their moduli spaces},
Invent. Math. \textbf{97} (1989), no.~3, 613--670.

\bibitem{Voi}
C.~Voisin,
\href{https://www.numdam.org/item/AST_2008__322__1_0/}{\emph{Rationally connected 3-folds and symplectic geometry}},
Ast\'erisque \textbf{322} (2008), 1--21.

\bibitem{WZ}
J.~Wu and C.~Zhou,
\emph{Two-point Gromov--Witten nonvanishing on rationally connected threefolds},
preprint, \arx{2612.19970} (2026).

\end{thebibliography}
\end{document}